\documentclass[11pt,reqno]{amsart}

\usepackage[text={160mm,240mm},centering]{geometry}            % See geometry.pdf to learn the layout options. There are lots.
\usepackage{tikz}
\usepackage{tikz-3dplot}
\usetikzlibrary{arrows.meta}%画箭头，并非必需
\usetikzlibrary{commutative-diagrams}%交换图
\usetikzlibrary{cd}
\usepackage{amssymb}
\usepackage{amsmath}
\usepackage{longtable}
\usepackage{textcomp}
\usepackage{xcolor}
\definecolor{navyblue}{RGB}{25,45,80}
\usepackage[colorlinks=true,
            linkcolor=navyblue,
            citecolor=navyblue,
            urlcolor=navyblue]{hyperref}
\newtheorem{theorem}{Theorem}[section]
\newtheorem{lemma}[theorem]{Lemma}
\newtheorem{proposition}[theorem]{Proposition}

\newtheorem{conjecture}[theorem]{Conjecture}
\newtheorem{corollary}[theorem]{Corollary}

\theoremstyle{definition}

\newtheorem{example}[theorem]{Example}

\newtheorem*{claim}{Claim}

\theoremstyle{remark}
\newtheorem{remark}[theorem]{Remark}

\numberwithin{equation}{section}

\usepackage{enumitem}
\setlist[enumerate,1]{label=(\roman*)}

\newcommand{\m}{\mathfrak{m}}
\newcommand{\n}{\mathfrak{n}}
\newcommand{\p}{\mathfrak{p}}
\newcommand{\q}{\mathfrak{q}}
\newcommand{\chara}{\mathrm{char}}

\newcommand{\Min}{\mathrm{Min}}
\newcommand{\htt}{\mathrm{ht}}
\newcommand{\Frac}{\mathrm{Frac}}
\newcommand{\Spec}{\mathrm{Spec}}
\newcommand{\epf}{\mathrm{epf}}
\newcommand{\ppt}{\mathrm{ppt}}
\newcommand{\lct}{\mathrm{lct}}
\newcommand{\fpt}{\mathrm{fpt}}

\begin{document}

\title{Multiplicity bounds and singularity thresholds in arbitrary characteristic}

\author{Hongrui Ma}
\address{Department of Mathematical Sciences,
Tsinghua University, Beijing, 100084, P. R. China.}
%\curraddr{Department of Mathematics and Statistics,
%Case Western Reserve University, Cleveland, Ohio 43403}
\email{mhr23@mails.tsinghua.edu.cn}

\author{Huaiqing Zuo}
\address{Department of Mathematical Sciences,
Tsinghua University,
Beijing, 100084, P. R. China.}
\email{hqzuo@mail.tsinghua.edu.cn}

%\thanks{Zuo is supported by NSFC Grant 12271280 and BJNSF Grant 1252009}

%    General info
%\subjclass[2020]{Primary 54C40, 14E20; Secondary 46E25, 20C20}

%\date{January 1, 2001 and, in revised form, June 22, 2001.}


%\keywords{algebraic geometry, singularity theory}

\begin{abstract}
Let $(R,\mathfrak m)$ be a $d$-dimensional Noetherian local ring of arbitrary characteristic, $d \ge 1$. Let $I$ be an $\mathfrak m$-primary ideal, and $J$ be a parameter ideal. We prove that, for $M\ge 1$, if $I^M \subseteq J$, then $e(J) \le ((M+d-1)/d)^d e(I)$. This answers a conjecture by Huneke, Takagi and Watanabe and implies the \(F\)-threshold conjecture of Huneke, Mustaţă, Takagi and Watanabe. We also show that, if $R$ is regular of mixed characteristic, then $e(I)\ppt(I)^d \ge d^d$, where $\ppt(I)$ is the perfectoid pure threshold of $I$. As an application, we prove Shibata's conjecture on the multiplicity of log canonical complete intersection singularities and establish its positive and mixed characteristic analogues.

\par\smallskip
\begingroup
\makeatletter
\renewcommand{\keywordsname}{Keywords}
\renewcommand{\subjclassname}{MSC 2020}
\noindent\@setkeywords\par
\noindent\@setsubjclass\par
\makeatother
\endgroup
    
\end{abstract}

\maketitle

\section{Introduction}
The log canonical threshold $\lct$ and the $F$-pure threshold $\fpt$ are numerical invariants that measure the singularities of pairs in characteristic zero and positive characteristic, respectively. They are closely related via reduction modulo \(p\); see \cite[Theorem 3.4]{test-multiplier}.

In \cite[Theorem 1.2]{e-lct}, de Fernex, Ein, and  Musta\c{t}\u{a} proved that if $(R,\mathfrak m)$ is a $d$-dimensional local ring of a smooth variety
over a field of characteristic zero, $I$ is an $\mathfrak m$-primary
ideal, and $e(I)$ denotes the Hilbert–Samuel multiplicity of $I$, then
\begin{equation}\label{eq-e-lct}
    e(I)\lct(I)^d \ge d^d.
\end{equation}
Takagi and Watanabe subsequently
proved the corresponding inequality
\begin{equation}\label{eq-e-fpt}
    e(I)\fpt(I)^d \ge d^d
\end{equation}
for $\mathfrak m$-primary ideals in $d$-dimensional $F$-finite regular local rings of positive characteristic \cite[Proposition 4.5]{e-fpt}.

Motivated by these inequalities, Huneke, Mustaţă, Takagi and Watanabe \cite[Conjecture 5.1]{HMTW} proposed the following conjecture relating Hilbert–Samuel multiplicities to \(F\)-thresholds.
\begin{conjecture}\label{conj-HMTW}
    Let \((R,\mathfrak m)\) be an \(n\)-dimensional Noetherian local ring of characteristic \(p>0\), where \(n\geq 1\). Let \(I,J\) be \(\mathfrak m\)-primary ideals, with \(J\) a parameter ideal. Then $$e(I) \geq (\frac{n}{c^J(I)})^n e(J),$$ where $c^J(I)$ is the $F$-threshold of $I$ with respect to $J$, which is defined by
    $$\nu^J_I(p^e)=\max\{m \in \mathbb{Z}_{\ge 0}:I^m \nsubseteq J^{[p^e]}\}, \quad c^J(I)=\lim_{e \rightarrow \infty} \frac{\nu^J_I(p^e)}{p^e}.$$ The limit exists by \cite[Theorem 3.4]{cJI}.
\end{conjecture}
Huneke, Mustaţă, Takagi and Watanabe proved the conjecture for one-dimensional analytically irreducible local domains \cite[Proposition 5.5]{HMTW}, and for regular local rings when $J$ is generated by powers of a regular system of parameters \cite[Theorem 5.6]{HMTW}.

Subsequently, Huneke, Takagi and Watanabe \cite[Conjecture 2.6]{HTW} explicitly formulated the following characteristic-free version.
\begin{conjecture}\label{conj-HTW}
    Let \((R,\mathfrak m)\) be an \(n\)-dimensional Noetherian local ring, where \(n\geq 1\). Let \(I,J\) be \(\mathfrak m\)-primary ideals, with \(J\) a parameter ideal. If $I^{N+1} \subseteq J$ for some integer $N \geq 0$, then $$e(I) \geq (\frac{n}{n+N})^n e(J).$$
\end{conjecture}

Conjecture \ref{conj-HTW} was proved in \cite[Theorem 2.8]{HTW} when \(R\) is a Noetherian graded algebra over a field and both \(I\) and \(J\) are generated by homogeneous systems of parameters. Dao and Smirnov \cite[Theorem 6.5]{Ilya} established Conjecture \ref{conj-HMTW} for two-dimensional regular local rings of positive characteristic when \(I=\mathfrak m\). Their results also yield Conjecture \ref{conj-HTW} in the same setting with \(I=\mathfrak m\). More recently, Meng and Mukhopadhyay \cite{Meng} obtained an equivalent formulation of Conjecture \ref{conj-HMTW} in terms of \(h\)-functions.

Rodr\'iguez-Villalobos introduced BCM-thresholds for principal ideals as characteristic-free analogues of $F$-thresholds \cite[Definition~3.0.1]{BCM-hypersurface}. Later, Rodr\'iguez-Villalobos and Schwede extended the BCM-thresholds $c^J_B(I)$ to arbitrary ideals \cite[Definition~4.1]{BCM-threshold}. They proved a mixed-characteristic analogue of Conjecture \ref{conj-HMTW}, replacing $c^J(I)$ by $c^{J\widehat{R}}_B(I\widehat{R})$ with a sufficiently large perfectoid big Cohen-Macaulay $(\widehat{R})^+$-algebra $B$, when $(R,\mathfrak m)$ is a regular local ring essentially of finite type over a mixed-characteristic DVR and $J$ is generated by powers of a regular system of parameters.

In our previous work, we established inequalities relating the multiplicity $e_R(I)$ of an $\mathfrak m$-primary ideal $I$ to its colength $\ell_R(R/I)$ \cite{growth-of-h} and used reduction modulo $p$
to study numerical invariants of singularities in arbitrary characteristic \cite{mu-tau}.

In this paper, we construct a function $V(s)=V(s;I,f)$ for an ideal $I$ and an element $f \in R$. Its value at the origin gives the multiplicity of $I$ on the hypersurface section $R/fR$, while its integral determines $e_R(I)$. This relation allows us to study questions of multiplicities by induction on dimension. In positive characteristic, the construction also yields an integral
formula for the $h$-function of $(I,(f))$ in the sense of Meng and Mukhopadhyay~\cite{Meng}.

\begin{theorem}\label{intro-thm-V}
\textup{(Section~\ref{section-V})}
Let $(R,\m)$ be a complete Noetherian normal local domain of dimension $d\ge2$, let $I$ be an $\m$-primary ideal, and let $0\ne f\in\m$ be such that $C=R/fR$ is reduced. Put $r=d-1$. For every $s\ge0$, the limit
 $$V(s)=V(s;I,f):=\lim_{m\to\infty}\frac{r!}{m^r}\,
 \ell_C\!\left(\frac{C}{(I^m:_R f^{\lfloor ms\rfloor})C}\right)$$
exists and satisfies
 $$V(0)=e_C(IC),\quad \int_0^\infty V(s)\,ds=\frac{e_R(I)}{d}.$$
Moreover, it has the following properties.
\begin{enumerate}
\item On $[0,\infty)$, $V(s)$ and $V(s)^{\frac{1}{r}}$ are Lipschitz, and $V(s)^{\frac{1}{r}}$
is non-increasing and convex.
\item Let $\alpha$ and $\beta$ be the minimum and maximum of $v(f)/v(I)$, respectively, as $v$ ranges over the Rees valuations of $I$. For $s\ge0$,
$$V(0)(1-\beta s)_+^r\le V(s)\le V(0)(1-\alpha s)_+^r,$$
where $u_+=\max\{u,0\}$.
\item If $\chara R=p>0$, then for every $a>0$,
\[
 h_a(I,(f);R)
 =\lim_{q=p^e\to\infty}
 \frac{\ell_R\bigl(R/(I^{\lceil aq\rceil}+(f^q))\bigr)}{q^d}
 =\frac{a^d}{r!}\int_0^{1/a}V(s)\,ds,
\]
where $h_a(I,(f);R)$ is the $h$-function of the pair $(I,(f))$.
\item For every $t>0$,
\[
 V(t)\le\frac{r^r}{d^dt}\,e_R(I),
\]
with equality if and only if $V(s)=V(0)\bigl(1-\frac{s}{dt}\bigr)_+^r$
for all $s\ge0$.
\end{enumerate}
\end{theorem}

Using $V$, we prove Conjectures~\ref{conj-HMTW} and~\ref{conj-HTW}
in full generality. Both conjectures follow from the next theorem, which holds in
arbitrary characteristic.

\begin{theorem}\label{intro-thm}\textup{(Theorem \ref{thm-main}, Theorem \ref{thm-main-eq})}
    Let $(R,\mathfrak m)$ be a Noetherian local ring of dimension $d\ge1$, let $I$ be an $\mathfrak m$-primary ideal, $J$ be a parameter ideal, and let $M\ge1$ be an integer. Suppose that one of the following holds.
\begin{enumerate}
 \item[\textup{(i)}] $I^M\subseteq J^+$, where $J^+$ denotes the plus closure.
 \item[\textup{(ii)}] $R$ has equal characteristic $p>0$ and $I^M\subseteq J^*$, where $J^*$ denotes the tight closure.
 \item[\textup{(iii)}] $R$ has mixed characteristic $(0,p)$, and $I^M\subseteq J^{\mathrm{epf}}$,
 where $J^{\mathrm{epf}}$ denotes the extended plus closure.
\end{enumerate}
Then
$$e(J)\le \left(\frac{M+d-1}{d}\right)^d e(I+J)
       \le \left(\frac{M+d-1}{d}\right)^d e(I). $$
    Assume further that $R$ is formally equidimensional. In each (i)-(iii), the equalities hold in both inequalities if and only if $\overline{J^d}=\overline{I^{M+d-1}},$ where $\overline{K}$ denotes the integral closure of an ideal $K \subseteq R$.
\end{theorem}
We also obtain the following inequalities in terms of thresholds.
\begin{theorem}\label{intro-thm-threshold}\textup{(Theorem \ref{thm-bcm-frob-main})}
    Let $(R,\mathfrak m)$ be a Noetherian local ring of dimension $d\ge1$. Let $I$ be an $\mathfrak m$-primary ideal and $J$ be a parameter ideal. 
    \begin{enumerate}
        \item If $R$ is a complete local domain of mixed characteristic $(0,p)$, then for every perfectoid big Cohen-Macaulay $R^+$-algebra $B$, $$e_R(J)\le \left(\frac{c^J_B(I)}{d}\right)^d e_R(I). $$
        \item If $R$ has equal characteristic $p>0$, then 
        $$e_R(J)\le \left(\frac{r^J(I)}{d}\right)^d e_R(I). $$
        \item If $R$ is a normal local domain essentially of finite type over a field of characteristic zero, then 
        $$e_R(J)\le \left(\frac{\lambda^J(\omega_R,I)}{d}\right)^d e_R(I). $$
    \end{enumerate}
    Assume further that \(R\) is formally equidimensional. In each (i) -(iii), the equality holds if and only if $\overline{J^a}=\overline{I^b}$ for some integers $a,b \ge 1$. For any such $a,b$, we have $c^J_B(I)=\frac{bd}{a}$, or $r^J(I)=\frac{bd}{a}$, $\lambda^J(\omega_R,I)=\frac{bd}{a}$, respectively. Here $c^J_B(I)$, $r^J(I)$ and $\lambda^J(\omega_R,I)$ denote the BCM-threshold, the $F$-threshold up to tight closure and the jumping number of $I$ with respect to $J$, respectively.
\end{theorem}

Recently, Cai, Fayolle, Ma, Schwede, Smirnov, Tucker, and Waldron introduced the perfectoid pure threshold $\ppt$ of an ideal as a mixed-characteristic analogue of the $F$-pure threshold \cite{ppt}. As a corollary of Theorem \ref{intro-thm-threshold}, we get
\begin{corollary}\textup{(Corollary \ref{cor-e-ppt})}
    Let $(R,\mathfrak m)$ be a $d$-dimensional regular local ring of mixed characteristic $(0,p)$. 
    For every $\mathfrak m$-primary ideal $I$, 
    \begin{equation}\label{eq-e-ppt}
        e(I)\ppt(I)^d \ge d^d.
    \end{equation}
    This gives the mixed-characteristic counterpart of \eqref{eq-e-lct} and \eqref{eq-e-fpt}.
\end{corollary}

As a further application of Theorem~\ref{intro-thm}, we obtain the
following multiplicity bounds for local complete intersections.

\begin{theorem}\label{intro-thm-ci}
\textup{(Theorem \ref{thm-ci-sing}, Theorem \ref{thm-Shibata})}
Let $(R,\m,k)$ be a reduced Noetherian local complete intersection of dimension $d\ge1$. For rational, Du Bois and log canonical singularities, assume that $R$ is essentially of finite type over a field of characteristic zero.
\begin{enumerate}
\item If $R$ has pseudo-rational, $F$-rational, BCM-rational, $+$-rational or rational singularities, then $e(R)\le 2^{d-1}$.
\item If $R$ has Du Bois, $F$-pure or perfectoid pure singularities, then $e(R)\le 2^d$.
\item In terms of the thresholds, set $h=\dim_k(\mathfrak m/\mathfrak m^2)-d$. If $h>0$, we have $$e(R)\le (1+\frac{d-\lceil c\rceil}{h})^h\le 2^{d-\lceil c\rceil},$$
where
\[c=
\begin{cases}
\lct(\m),
 & \text{if $R$ has log canonical singularities},\\[3pt]
\fpt(\m),
 & \text{if $R$ has $F$-pure singularities and is $F$-finite},\\[3pt]
\ppt(\m),
 & \text{if $R$ has perfectoid pure singularities}.
\end{cases}
\]
Moreover, $e(R)=2^{d-\lceil c\rceil}$ if and only if $\operatorname{edim}R=2d-\lceil c\rceil.$
\end{enumerate}
\end{theorem}
The log canonical case in \textup{(iii)} confirms a conjecture of Shibata \cite[Conjecture~1.3]{Shi-quotient}, while the other two provide its positive and mixed characteristic analogues. Example \ref{example-lc} shows that both bounds in (iii) are sharp.

The remainder of the paper is organized as follows. In Section \ref{section-V} we construct $V(s)$ and establish its basic properties. In Section \ref{section-mixed}, we prove Theorem \ref{intro-thm} and Theorem \ref{intro-thm-threshold} for complete local domains of mixed characteristic. In Section \ref{section-main}, we extend the mixed-characteristic case of Theorem \ref{intro-thm} from complete local domains to arbitrary Noetherian local rings. We also prove Theorem \ref{intro-thm} and Theorem \ref{intro-thm-threshold} in positive characteristic and then deduce the characteristic zero case by reduction modulo $p$, using Artin approximation. In Section \ref{section-application}, we prove that perfectoid pure thresholds $\ppt(I)$ coincide with BCM-thresholds $c^\m_{\widehat{R^+}_p}(I)$ in the regular case, hence yielding \eqref{eq-e-ppt}. We also provide multiplicity bounds for several classes of local complete intersections presented in Theorem \ref{intro-thm-ci}.

Throughout this paper, let $e_R(I)$ or $e(I)$ denote the Hilbert-Samuel multiplicity of the $\m$-primary ideal $I$ in $R$. For an $R$-module $M$, let $\ell_R(M)$ denote the length of $M$. Let $\Min(R)$ denote the set of minimal primes of $R$. For an ideal $I \subset R$, we write \(\overline I\) for its integral closure and $\Min_R(I)$ for the set of prime ideals $\p \subset R$ such that $\p /I$ is a minimal prime of $R/I$. We write $\Min(I)$ when $R$ is understood. In characteristic \(p>0\), the \(q\)-th Frobenius power of \(I=(x_1,\ldots,x_t)\) is \(I^{[q]}=(x_1^q,\ldots,x_t^q)\), where \(q=p^e\) and \(e\ge0\).

\subsection*{Acknowledgments and AI Declaration}

The authors used ChatGPT-6.2 Astra to assist with checking calculations and mathematical arguments, working out certain details of proofs, identifying relevant references, and improving the exposition of the manuscript. Examples~\ref{example} and~\ref{example-lc} were constructed by ChatGPT. While ChatGPT also suggested an inductive approach to the main theorem, the main ideas involved in carrying out the induction and establishing the results in Sections~\ref{section-V}, \ref{section-mixed}, \ref{section-main} and \ref{section-5.1} are due to the authors. All mathematical statements, proofs, and references have been carefully checked by the authors, who take full responsibility for the content of this paper.

The authors thank Dr. Cheng Meng for helpful discussions on the applications presented in Section \ref{section-5.2}. Zuo is supported by NSFC Grant 12671056 and BJNSF Grant 1252009.

\section{Multiplicity on a hypersurface}\label{section-V}

First we give a lemma showing the existence of a reduced hypersurface section.
\begin{lemma}\label{lemma-f-exists}
    Let $(R,\m,k)$ be a Noetherian complete normal local domain of dimension $d \ge 2$. Let $J$ be a parameter ideal. Given $y \in J \backslash \m J$ and height one prime ideals $V_1,\dots,V_s$ of $R$, there exists $f \in y+\m J$ such that $R/fR$ is reduced and equidimensional, and $f \notin \cup_{i=1}^s V_i$. For any generating set $J=(y,y_2,\dots, y_d)$, one has $J=(f,y_2,\dots,y_d)$.

    If $R$ has mixed characteristic $(0,p)$, then $f$ may additionally be chosen so that $p \notin P$ for $P \in \Min(fR)$.
\end{lemma}
\begin{proof}
    Write $J=(y,y_2,\dots,y_d)$. For every $g \in y+\m J$, Nakayama's lemma gives $J=(g,y_2,\dots,y_d)$. For each $P \in \Min(gR),$ $\htt P=1$ by Krull’s principal ideal theorem, and $\dim R/P=d-1$ by \cite[Corollary B.3.7]{Integral-closure-ideal}. Thus, every $R/gR$ is equidimensional. Since $R$ is a Noetherian normal domain, $R_P$ is a discrete valuation ring (DVR). Let $v_P$ denote the normalized valuation. As $J$ is a parameter ideal, we have
    \begin{equation}\label{eq-add-formula-lemma-section}
        e_R(J)=e_{R/gR}(J(R/gR))=\sum_{P \in \Min_R(gR)} v_P(g)e_{R/P}(J(R/P)).
    \end{equation}
    Here $v_P(g)=\ell_{R_P}(R_P/gR_P)$. The first equality is from \cite[Theorem 14.11]{Matsumura-commutative}, and the second uses the associativity formula. In particular, we have $\# \Min_R(gR) \leq e_R(J)$, where $\# \Min_R(gR)$ denotes the number of elements of $\Min_R(gR)$.

    Since $\htt V_i=1<d$ and $J$ is $\m$-primary, $J \nsubseteq V_i$. There exists $u \in \m J \backslash \cup_{i=1}^s V_i$ by prime avoidance (if $s=0,$ take $u=0$). Take $g=y+u^n$. Fix $i$. If \(y+u^m\) and \(y+u^n\) both belong to \(V_i\) for some \(m>n\), then $u^n(1-u^{m-n}) \in V_i$. $1-u^{m-n}$ is a unit in $R$, thus $u^n \in V_i$, which implies $u \in V_i$, a contradiction. So $y+u^n \in V_i$ for at most one $n$. Thus $g=y+u^n$ avoids all $V_i$ for $n \gg 0$. Therefore, the set $$G=\{g \in y+\m J : g \notin \cup_{i=1}^s V_i\}$$ is not empty. Choose $f \in G$ such that $\# \Min_R(fR)$ is maximal; such $f$ exists since $\# \Min_R(gR) \le e_R(J)$ for every $g \in G$. Write $\Min_R(fR)=\{P_1,\dots, P_r\}$.

    \begin{claim}
        $v_{P_j}(f)=1$ for every $1 \leq j \leq r$.
    \end{claim}
    \begin{proof}[Proof of the claim]
        If $v_{P_i}(f) \ge 2$ for some $i$, set $$H=(\m J)P_i \prod_{j \neq i}P_j^{v_{P_j}(f)+1}\prod_{l=1}^s V_l.$$ Since $f \in P_i$ and $f \notin \cup_{j=1}^s V_j$, all $V_j$ are distinct from $P_i$. Hence, all displayed factors except $P_i$ become the unit ideal in $R_{P_i}$, which gives $HR_{P_i}=P_iR_{P_i}$. We may choose $h \in H$ such that $v_{P_i}(h)=1$. Put $f'=f+h$, then $f' \in G$, and $v_{P_i}(f')=\min\{v_{P_i}(f),v_{P_i}(h)\}=1$, $v_{P_j}(f')=v_{P_j}(f)$ for $j \neq i$. Therefore, $f' \in P_j$ for all $j$, and since $\htt P_j=1$, $P_j$ is also minimal over $f'$. We have
        $$\sum_{P \in \Min_R(f'R)} v_P(f')e_{R/P}(J(R/P))=e_R(J)=\sum_{P \in \Min_R(fR)} v_P(f)e_{R/P}(J(R/P))$$
        by (\ref{eq-add-formula-lemma-section}). $v_{P_j}(f')=v_{P_j}(f)$ for $j \neq i$ and $v_{P_i}(f')=1<v_{P_i}(f)$ force $\#\Min_R(f'R)>\#\Min_R(fR)$, which contradicts the choice of $f$. Hence $v_{P_j}(f)=1$ for all $j$, as desired.
    \end{proof}

    Therefore, $fR_{P_i}=P_iR_{P_i}$. For the normal ring $R$, $R=\cap_{\htt P=1} R_P $ \cite[Theorem 11.5]{Matsumura-commutative} gives $$fR=\cap_{i=1}^r (fR_{P_i} \cap R)=\cap_{i=1}^r P_i=\sqrt{fR}.$$ Hence $R/fR$ is reduced.

    Finally, in mixed characteristic $(0,p)$, apply the result to the finite set of height one prime ideals $\{V_1,\dots,V_s\} \cup \Min(pR)$. Then for $P \in \Min(fR),$ $p \notin P$.
\end{proof}

Now keep $(R,\m)$ as in Lemma \ref{lemma-f-exists}. There exists $0 \neq f \in \m$ such that $R/fR$ is reduced. Fix an $\m$-primary ideal $I \subset R$. Put $C=R/fR$ and $$A_{m,j}(I,f)=(I^m:_R f^j)C, \quad A_m(s;I,f)=A_{m,\lfloor ms \rfloor}(I,f)$$ for integers $m \ge 1,j \ge 0$ and a real number $s \ge 0$. We may write $A_{m,j}$ and $A_{m}(s)$ if $I,f$ are clear. We have
\begin{equation}\label{eq-Amj-filtration}
    C/A_{m,j}\ \xrightarrow[\bar x\mapsto xf^j]{\ \sim\ }\ (f^jR+I^m)/(f^{j+1}R+I^m).
\end{equation}
Indeed, $xf^j\in f^{j+1}R+I^m$ if and only if $(x-fy)f^j\in I^m$ for some $y\in R$, so the kernel in $R$ is $fR+(I^m:_R f^j)$. In particular, we have
$$(IC)^m\subseteq A_{m,j},\quad
 0\le\ell_C(C/A_{m,j})\le\ell_C(C/(IC)^m)<\infty,\quad
 f^j\in I^m\ \Longrightarrow\ A_{m,j}=C. $$

Let $v_1,\ldots,v_N$ be the Rees valuations of $I$ \cite[Definition 10.1.1]{Integral-closure-ideal}, normalized to have value group $\mathbb Z$. Write $v_i(I)=\min_{x\in I}v_i(x)$. For $0\ne x\in R$, set
$v_I(x)=\max\{n\in\mathbb Z_{\ge 0}:x\in I^n\}$. Put
\begin{equation}\label{eq-alpha-beta-valuaiton-def}
    \alpha=\min_i\frac{v_i(f)}{v_i(I)},\quad \beta=\max_i\frac{v_i(f)}{v_i(I)}.
\end{equation}
Then $0<\alpha\le\beta<\infty$, and by \cite[Lemma~10.1.5]{Integral-closure-ideal},
\begin{equation}\label{eq-V-bar-def}
    \overline{v}_I(f):=\lim_{k\to\infty}\frac{v_I(f^k)}{k}=\alpha.
\end{equation}

We write $u_+=\max\{u,0\}$.

\begin{proposition}\label{prop-V}
    For $s \ge 0$, $d=\dim R \geq 2$ and $r=d-1 \ge 1$, both limits below exist.
    $$ V(s;I,f)=\lim_{m\to\infty}\frac{r!\,\ell_C(C/A_m(s;I,f))}{m^r},\quad
 G(s;I,f)=\lim_{m\to\infty} \frac{\ell_R(R/(I^m+(f^{\lfloor ms\rfloor})))}{m^d}. $$
 We may write $V(s)$ and $G(s)$ if $I,f$ are clear. Moreover, the following properties hold.
 \begin{enumerate}
     \item Let $H(s)=V(s)^{\frac{1}{r}}$. On $[0,\infty)$, the function $V(s)$ is continuous, and $H(s)$ is continuous, non-increasing and convex, and $H(s)=0$ for $s \gg 0$.
     \item For every $s\ge 0$,
    $$e_C(IC)(1-\beta s)_+^r\le V(s)\le e_C(IC)(1-\alpha s)_+^r.$$
     In particular, $V(0)=e_C(IC)$ and $H(s)=0$ for $s\ge 1/\alpha$.
     \item We have
     $$ G(s)=\frac{1}{r!}\int_0^s V(u)\,du,\qquad \int_0^\infty V(u)\,du=\frac{e_R(I)}{d}. $$
Thus $G(s) \in \mathrm{C}^1([0,\infty))$ and $G'(s)=\frac{1}{r!}V(s)$ for $s\ge0$. $G(s)$ is non-decreasing and concave.
    \item For $t > 0$, we have 
\begin{equation}\label{eq-max-V}
 V(t)\le \frac{r^r}{d^d t}\,e_R(I).
\end{equation}
Equality in (\ref{eq-max-V}) holds if and only if $H(t) \neq 0$ and
$$H(s)=H(t)\left(\frac{dt-s}{rt}\right)_+ $$
for all $s>0$.
 \end{enumerate}

\iffalse
 Let $H(s)=V(s)^{\frac{1}{r}}$. On $[0,\infty)$, the function $V(s)$ is continuous, $H(s)$ is continuous, non-increasing and convex, and $H(s)=0$ for $s \gg 0$. Moreover, 
 $$ G(s)=\frac{1}{r!}\int_0^s V(u)\,du,\qquad \int_0^\infty V(u)\,du=\frac{e_R(I)}{d}. $$
Thus $G(s) \in \mathrm{C}^1([0,\infty))$ and $G'(s)=\frac{1}{r!}V(s)$ for $s\ge0$. $G(s)$ is non-decreasing and concave.

For $t > 0$, we have 
\begin{equation}\label{eq-max-V}
 V(t)\le \frac{r^r}{d^d t}\,e_R(I).
\end{equation}
Equality in (\ref{eq-max-V}) holds if and only if $H(t) \neq 0$ and
$$H(s)=H(t)\left(\frac{dt-s}{rt}\right)_+ $$
for all $s>0$, where $u_+=\max\{u,0\}$.
\fi
\end{proposition}
\begin{proof}
    The ideals $A_{m,j}$ increase with $j$ and satisfy $A_{m,j}A_{m',j'}\subseteq A_{m+m',j+j'}$. Put $\m_C=\m C$ the maximal ideal of $C$, $B_0(s)=C$ and $B_m(s)=A_m(s) \cap \m_C$ for $m \geq 1$. Then each $B_m$ is a proper $\m_C$-primary ideal of $C$ since $(IC)^m \subseteq B_m(s) \subseteq \m_C$. We have $B_m(s)=A_m(s)$ when $A_m(s)$ is proper, and $B_m(s)=\m_C$ if $A_m(s)=C$. Thus $$|\ell_C(C/B_m(s))-\ell_C(C/A_m(s))| \le 1 .$$
    For fixed $s$, $\lfloor ms\rfloor+\lfloor m's\rfloor \le\lfloor(m+m')s\rfloor$ gives $B_m(s)B_{m'}(s)\subseteq B_{m+m'}(s)$. Since $C$ is reduced and complete, applying \cite[Theorem 6.5]{V-exist} to $\{B_m(s)\}_{m \ge 1}$, the limit defining $V(s)$ exists, and
    \begin{equation}\label{eq-V-limit}
        V(s)=\lim_{m\to\infty}\frac{r!\,\ell_C(C/B_m(s))}{m^r}=\lim_{m\to\infty}\frac{e_C(B_m(s))}{m^r}.
    \end{equation}

    (i) For $s \le t$ one has $A_m(s)\subseteq A_m(t)$, so $V(s)\ge V(t)$, $H(s) \ge H(t)$. Hence $V(s),H(s)$ are non-increasing. For integers $a,b >0$, put $u=\frac{as+bt}{a+b}$. We have $B_m(s)^aB_m(t)^b\subseteq B_{(a+b)m}(u)$. By the Minkowski inequality of multiplicities \cite[Corollary 17.7.3(3)]{Integral-closure-ideal}, we have 
    $$e_C(B_{(a+b)m}(u))^{1/r}\le a\,e_C(B_m(s))^{1/r}+b\,e_C(B_m(t))^{1/r}.$$
    Passing to the limit by (\ref{eq-V-limit}), we obtain $$H(u) \le \frac{aH(s)+bH(t)}{a+b}.$$
    Since \(H\) is non-increasing, the inequality extends from rational to real weights. Hence $H(s)$ is convex and continuous on $(0,\infty)$. Then $V(s)$ is continuous on $(0,\infty)$.

    Next, we prove the right continuity of $V(s)$ at $s=0$. Fix $s\ge 0$. For $m\ge 1$, set $j=\lfloor ms\rfloor$ and
    \[
        a_m=\max\{1,m-v_I(f^j)\},\quad b_m=\lfloor(m-j\beta)_+\rfloor,
    \]
    where $\alpha$ and $\beta$ are as defined in \eqref{eq-alpha-beta-valuaiton-def}. We claim that
    \begin{equation}\label{eq-V-ideal-bounds}
        (IC)^{a_m}\subseteq B_m(s)\subseteq A_m(s)\subseteq\overline{(IC)^{b_m}}.
    \end{equation}
    The first inclusion follows from $I^{a_m}f^j\subseteq I^m$ and $a_m\ge 1$.
    For the last inclusion, let $0\ne x\in(I^m:_R f^j)$. Then for $1\le i\le N$,
    $$\frac{v_i(x)}{v_i(I)} \ge m-j\frac{v_i(f)}{v_i(I)} \ge m-j\beta.$$
    Thus $x\in\overline{I^{b_m}}$ by the Rees valuation criterion
    \cite[Remark 10.1.4]{Integral-closure-ideal}, and its image in $C$ belongs to
    $\overline{(IC)^{b_m}}$. Since integral closure preserves multiplicity, \eqref{eq-V-ideal-bounds} gives
    \begin{equation}\label{eq-V-mult-bounds}
        b_m^r e_C(IC)\le e_C(B_m(s))\le a_m^r e_C(IC),
    \end{equation}
    where the lower bound is trivial if $b_m=0$.
    As $\frac{a_m}{m}\to(1-\alpha s)_+$ and $\frac{b_m}{m}\to(1-\beta s)_+$, \eqref{eq-V-limit} yields
    \begin{equation}\label{eq-V-e-s=0}
        e_C(IC)(1-\beta s)_+^r\le V(s)\le e_C(IC)(1-\alpha s)_+^r
    \end{equation}
    for $s \ge 0$. In particular, $V(0)=e_C(IC)$. As $s \to 0$, both sides converge to $e_C(IC)=V(0)$. Thus, $V(s)$ is continuous at $0^+$. That is, $V(s),H(s)$ are continuous on $[0,\infty)$.

    (ii) This result is already given by \eqref{eq-V-e-s=0}.

    \iffalse
    Next, we prove the right continuity of $V(s)$ at $s=0$. By the Artin-Rees lemma, there exists an integer $h \ge 1$ such that, for every $m \ge h$, we have $$I^m\cap fR=I^{m-h}(I^h\cap fR)\subseteq I^{m-h}fR=fI^{m-h}.$$ Take $x \in I^m:_R f$, then $fx \in I^m \cap fR \subseteq fI^{m-h}$. Since $f$ is a nonzerodivisor, we have $x \in I^{m-h}$ for $m \ge h$. That is, 
    \begin{equation}\label{eq-artin-rees-1}
        I^m:_Rf \subseteq I^{(m-h)_+}
    \end{equation}
    for every integer $m \ge 0$. Now take $x \in I^m:_R f^j$, then $f^{j-1}x \in I^{(m-h)_+}$ by \eqref{eq-artin-rees-1}. Using \eqref{eq-artin-rees-1} again, we get $f^{j-2}x \in I^{(m-2h)_+}$. Finally, we get 
    \begin{equation}\label{eq-artin-rees-m}
        I^m:_R f^j \subseteq I^{(m-jh)_+} 
    \end{equation}
    for all integers $m,j \ge 0$. Modulo $f$, this gives 
    $$(IC)^m \subseteq A_{m,j} \subseteq (IC)^{m-jh} $$ for $m \ge jh$. Choose $0 \le s < \frac{1}{h}$ and $j=\lfloor ms \rfloor$. Taking the length and passing to the limit, since $m-\lfloor ms \rfloor h \rightarrow \infty$ and $\frac{m-\lfloor ms \rfloor h}{m} \rightarrow 1-hs$ as $m \rightarrow \infty$  we get 
    \begin{equation}\label{eq-V-e-s=0}
        (1-hs)^r e_C(IC) \le V(s) \le e_C(IC).
    \end{equation}
    Since $A_{m,0}=(IC)^m,\ V(0)=e_C(IC)$. As $s \to 0$, both sides converge to $e_C(IC)=V(0)$. Thus, $V(s)$ is continuous at $0^+$. That is, $V(s),H(s)$ are continuous on $[0,\infty)$.
    \fi

    (iii) By (\ref{eq-Amj-filtration}), we have $$\ell_R(R/(I^m+(f^{\lfloor ms \rfloor})))=\sum_{j=0}^{\lfloor ms \rfloor-1}\ell_C(C/A_{m,j}), $$ which gives
    \begin{equation}\label{eq-V-sum-integral}
        \frac{\ell_R(R/(I^m+(f^{\lfloor ms \rfloor})))}{m^d}=\frac{1}{r!}\cdot\frac{1}{m}\sum_{j=0}^{\lfloor ms \rfloor-1}\frac{r!}{m^r} \ell_C(C/A_{m,j}).
    \end{equation}
    Let $$V_m(u)=\frac{r!\ell_C(C/A_m(u))}{m^r}.$$
    For $u \in [\frac{j}{m},\frac{j+1}{m})$, $V_m(u)=\frac{r!\ell_C(C/A_{m,j})}{m^r}.$ Thus (\ref{eq-V-sum-integral}) becomes
    \begin{equation}\label{eq-V-sum-integral-2}
        \frac{\ell_R(R/(I^m+(f^{\lfloor ms \rfloor})))}{m^d}=\frac{1}{r!}\int_0^\frac{\lfloor ms \rfloor}{m}V_m(u)du.
    \end{equation}
    Since $(IC)^m \subseteq A_m(u)$, the function $V_m(u)$ is uniformly bounded by $\frac{r!\ell_C(C/(IC)^m)}{m^r}=O(1)$, as it has the limit $e_C(IC)$. Therefore, let $m \rightarrow \infty$, then $V_m(u) \rightarrow V(u)$, and (\ref{eq-V-sum-integral-2}) becomes
    $$G(s)=\lim_{m \rightarrow \infty}\frac{\ell_R(R/(I^m+(f^{\lfloor ms \rfloor})))}{m^d} =\frac{1}{r!}\int_0^s V(u)du$$ by dominated convergence.
    Hence $G(s) \in \mathrm{C}^1((0,\infty))$ and $G'(s)=\frac{1}{r!}V(s)$ for $s\ge0$, with the right derivative at $0$. $V(s) \ge 0$ gives $G(s)$ is non-decreasing. $V(s)$ is non-increasing, which gives $G(s)$ is concave. 

    Choose an integer $s_0 \geq 1$ such that $f^{s_0} \in I$, then $f^{ms_0} \in I^m$ and hence $V(u)=0$ for $u \ge s_0$ and $G(s_0)=\lim_{m \rightarrow \infty}\frac{\ell_R(R/I^m)}{m^d}=\frac{e_R(I)}{d!}$. This gives
    \begin{equation}\label{eq-V-int-0-infty}
        \int_0^\infty V(u)du=r!G(s_0)=\frac{e_R(I)}{d}. 
    \end{equation}

    (iv) Fix $t>0$ with $H(t)>0$. Since $H$ is convex and non-negative, the right derivative $H_+'(t)$ always exists, and $$H(s)\ge (H(t)+H_+'(t)(s-t))_+=H(t)(1+\lambda (1-\frac{s}{t}))_+$$ holds for every $s>0$, where $\lambda=\frac{-tH_+'(t)}{H(t)}$. Since \(H(\frac{1}{\alpha})=0<H(t)\) by \eqref{eq-V-e-s=0}, convexity gives $$H'_+(t)\leq-\frac{H(t)}{\frac{1}{\alpha}-t}<0.$$ Thus $\lambda>0$ and
    we have 
    $$\frac{\int_0^\infty V(s)ds}{tV(t)}=\frac{1}{tH(t)^r}\int_0^\infty H(s)^r ds \geq \frac{1}{t}\int_0^\infty (1+\lambda(1-\frac{s}{t}))_+^r ds =\frac{(1+\lambda)^d}{d\lambda} \ge (\frac{d}{r})^r.$$ The last inequality is because the function $\lambda\mapsto(1+\lambda)^d/(d\lambda)$ has its unique minimum at $\lambda=1/r$. Together with (\ref{eq-V-int-0-infty}), we get $$V(t) \le \frac{r^r}{d^dt}e_R(I).$$ Equality holds if and only if $H(t)>0,$ $\lambda=\frac{1}{r}$ and $H(s)=H(t)(1+\lambda (1-\frac{s}{t}))_+$ almost everywhere. Since $H(s)$ is continuous on $(0,\infty)$, $H(s)=H(t)(\frac{dt-s}{rt})_+$ for $s>0$.
\end{proof}

The next proposition determines where \(V\) is positive.
\begin{proposition}\label{prop-support-V}
    Let \(I, f\) be as above. We have 
    $$\{s\ge 0:V(s)>0\}=[0,\frac{1}{\alpha})=[0,\frac{1}{\overline{v}_I(f)}).$$
\end{proposition}
\begin{proof}
    By \eqref{eq-V-e-s=0}, it remains to prove that $V(s)>0$ for $\frac{1}{\beta}\le s<\frac{1}{\alpha}$.
    We follow the proof of \cite[Claim~4.2]{polstra}, using the Rees valuations of $I$ in place of those of $\m$. Renumber the valuations so that $\alpha=\frac{v_1(f)}{v_1(I)}$.
    
    Since $R$ is analytically irreducible and the $v_i$ are divisorial valuations centered at $\m$, the Izumi--Rees theorem \cite[Theorem~1.3]{vI-cor-2.3} gives $E\ge 1$ such that $v_1\le E v_i$ on $R$ for every $i$. By \cite[Corollary~2.9]{polstra}, $v_i(I)\le e_R(I)$. Thus for a fixed integer $m \ge 1$ and $0\ne x\in(I^m:_R f^{\lfloor ms\rfloor})$, we have $xf^{\lfloor ms\rfloor} \in I^m$, and
    $$\frac{v_i(x)}{v_i(I)}\ge\frac{v_1(x)}{E e_R(I)}\ge \frac{mv_1(I)-\lfloor ms\rfloor v_1(f)}{E e_R(I)}     \ge m\,\frac{v_1(I)(1-\alpha s)}{E e_R(I)}>0.$$
    Set $\delta=\frac{v_1(I)(1-\alpha s)}{E e_R(I)}$, then $\frac{v_i(x)}{v_i(I)}\ge m\delta$ yields $A_m(s)\subseteq\overline{(IC)^{\lfloor m\delta\rfloor}}$.
    As in \eqref{eq-V-ideal-bounds} and \eqref{eq-V-mult-bounds}, letting $m \to \infty$, we obtain $V(s)\ge\delta^r e_C(IC)>0$.
\end{proof}

\begin{example}\label{example}
    Let $R=k[[x,y]]$, $f=x$, and $I=(x^4,xy,y^4)$. Then $C=k[[y]]$ and $A_{m,j}=(y^{b_m(j)}),$ where $b_m(j)=\min\{b\ge0:x^jy^b\in I^m\}.$

Each $x^jy^b\in I^m$ satisfies $3j+b\ge4m$ and $j+3b\ge4m$. For
$0\le j\le m$, $(xy)^j(y^4)^{m-j}=x^jy^{4m-3j}$. For $m\le j\le4m$
put $i=\lfloor(j-m)/3\rfloor$. Then $(x^4)^i(xy)^{m-i}$ divides
$x^jy^{m-i}$ and $m-i=\lceil(4m-j)/3\rceil$. For $j\ge4m$,
$x^j\in I^m$. Thus
\[
 b_m(j)=
 \begin{cases}
 4m-3j,&0\le j\le m,\\
 \lceil(4m-j)/3\rceil,&m\le j\le4m,\\
 0,&j\ge4m.
 \end{cases}
\]
Taking limits and integrating gives
\[
 V(s)=
 \begin{cases}
 4-3s,&0\le s\le1,\\
 (4-s)/3,&1\le s\le4,\\
 0,&s\ge4,
 \end{cases}
 \qquad
 G(s)=
 \begin{cases}
 4s-3s^2/2,&0\le s\le1,\\
 4-(4-s)^2/6,&1\le s\le4,\\
 4,&s\ge4.
 \end{cases}
\]
In particular, $$e_R(I)=2\int_0^\infty V(s)\,ds=8.$$
\end{example}

We have the following properties of $V(s),H(s),G(s)$.

\begin{proposition}
    With the notation of Proposition \ref{prop-V}, the following hold.
    \begin{enumerate}
        \item $V(s;I,f)=V(s;\overline{I},f),$ $ G(s;I,f)=G(s;\overline{I},f)$.
        \item $V(s;I^b,f)=b^rV(\frac{s}{b};I,f), $ $ G(s;I^b,f)=b^dG(\frac{s}{b};I,f)$ for every integer $b \ge 1$.
        \item Fix $I,f$. On $[0,\infty)$, $V(s)$ and $H(s)$ are Lipschitz continuous. Specifically, 
        $$|H(s)-H(t)|\le\beta H(0)|s-t|,\quad |V(s)-V(t)|\le r\beta V(0)|s-t|.$$
    \end{enumerate}
\end{proposition}
\begin{proof}
    (i) It suffices to show $G(s;I,f)=G(s;Q,f)$, where $Q \subseteq I$ is a reduction of $I$. There exists an integer $l \ge 1$ such that $I^{l+1}=I^lQ$, which implies $Q^m \subseteq I^m \subseteq Q^{m-l}$ for $m \ge l$. This yields
    $$ \ell_R\!\left(\frac R{Q^{m-l}+(f^{\lfloor ms \rfloor})}\right) \le \ell_R\!\left(\frac R{I^m+(f^{\lfloor ms \rfloor})}\right) \le \ell_R\!\left(\frac R{Q^m+(f^{\lfloor ms \rfloor})}\right).$$ Since $\ell_R(Q^{m-l}/Q^m)=O(m^{d-1})$ as $m \rightarrow \infty$, dividing by $m^d$ and passing to the limit gives $G(s;Q,f)=G(s;I,f)$. Since $G'(s)=\frac{1}{r!}V(s)$, we get $V(s;I,f)=V(s;Q,f)$ for $s>0$. The continuity of $V(s)$ gives the case $s=0$.
    
    (ii) We have $$V(s;I^b,f)=b^r\lim_{m\to\infty}\frac{r!}{(bm)^r}\ell_C\!\left(\frac{C}{(I^{bm}:_R f^{\lfloor (bm)(s/b)\rfloor})C}\right)=b^r V(\frac{s}{b};I,f).$$ The assertion for \(G\) follows in the same way.
    
    (iii) By \eqref{eq-V-e-s=0}, $H(u)\ge H(0)(1-\beta u)_+$ for all $u\ge 0$. Hence for $u>0$,
    \begin{equation}\label{eq-lip-1}
        \frac{H(u)-H(0)}{u}\ge -\beta H(0).
    \end{equation}
    Since $H$ is convex and non-increasing, for $0<u<v$, $H(u)\le \left(1-\frac uv\right)H(0)+\frac uv H(v)$. That is,
    \begin{equation}\label{eq-lip-2}
        \frac{H(u)-H(0)}{u}\le\frac{H(v)-H(u)}{v-u}\le 0.
    \end{equation}
    This proves the Lipschitz continuity for $H$, including $u=0$ by \eqref{eq-lip-1}. Since $V=H^r$ and $0\le H(s)\le H(0)$, we have
    $$|V(s)-V(t)| \le rH(0)^{r-1}|H(s)-H(t)| \le r\beta V(0)|s-t|.$$
    The Lipschitz continuity for $V$ follows.
\end{proof}

For \(a>0\), set \(\Phi(a;I,f)=a^d G(\frac{1}{a};I,f)\). Taking \(n=\lceil am\rceil\) in the definition of \(G\), since $\frac{\lceil am \rceil }{m} \to a$, we obtain
\begin{equation}\label{eq-def-Phi}
    \Phi(a;I,f)=\lim_{m\to\infty}\frac{\ell_R(R/(I^{\lceil am\rceil}+(f^m)))}{m^d}.
\end{equation}

\begin{proposition}\label{prop-eR-eC}
    We have $$\Phi(a;I,f)=\frac{e_R(I)}{d!}a^d $$ for $0<a\le \overline{v}_I(f)$, and $$\lim_{a\to\infty}\frac{\Phi(a;I,f)}{a^{d-1}}=\frac{e_{R/fR}(I(R/fR))}{(d-1)!}.$$ Moreover, 
    \begin{equation}\label{eq-Phi-ineq}
        \Phi(a;I,f)\ge \frac{e_R(I)}{d!}(a^d-(a-\overline{v}_I(f))_+^d).
    \end{equation}
\end{proposition}
\begin{proof}
    We still write $C=R/fR$. By Proposition \ref{prop-support-V}, $V(s)=0$ for $s \ge \frac{1}{\overline{v}_I(f)}$. Then for $0<a\le \overline{v}_I(f)$, $$a^dG(\frac{1}{a})=\frac{a^d}{r!} \int_0^{\frac{1}{a}} V(s)ds=\frac{a^d}{r!}\int_0^\infty V(s)ds=\frac{e_R(I)}{d!}a^d$$ by Proposition \ref{prop-V}, and
    $$\lim_{a\to\infty}\frac{\Phi(a;I,f)}{a^{d-1}}=\frac{e_C(IC)}{(d-1)!}$$ follows by $$G'(0+)=\frac{1}{r!}V(0)=\frac{e_C(IC)}{(d-1)!}.$$

    Fix \(a>0\). By \eqref{eq-V-bar-def}, $\frac{v_I(f^m)}{m}\to \overline{v}_I(f)$ as $m\to\infty$. Since \(f^m\in I^{v_I(f^m)}\), we have
    $$I^{(\lceil am\rceil-v_I(f^m))_+} \subseteq (I^{\lceil am\rceil}:_R f^m).$$
    We have the exact sequence
    \[
  0\longrightarrow
\frac{R}{(I^{\lceil am\rceil}:f^m)}
\xrightarrow{\ \cdot f^m\ }
\frac{R}{I^{\lceil am\rceil}}
\longrightarrow
\frac{R}{I^{\lceil am\rceil}+(f^m)}
\longrightarrow 0,
\]
    which gives 
$$\ell_R\!\left(\frac{R}{I^{\lceil am\rceil}+(f^m)}\right)
=\ell_R\!\left(\frac{R}{I^{\lceil am\rceil}}\right)
  -\ell_R\!\left(\frac{R}{(I^{\lceil am\rceil}:f^m)}\right)
\ge
  \ell_R\!\left(\frac{R}{I^{\lceil am\rceil}}\right)
  -\ell_R\!\left(\frac{R}{I^{(\lceil am\rceil-v_I(f^m))_+}}\right).$$
  Dividing by $m^d$ and passing to the limit, we get 
  $$\Phi(a;I,f)\ge \frac{e_R(I)}{d!}(a^d-(a-\overline{v}_I(f))_+^d).$$
\end{proof}

\begin{remark}
    Proposition \ref{prop-eR-eC} shows that the function \(\Phi(a;I,f)\) relates the multiplicity \(e_R(I)\) to the multiplicity \(e_{R/fR}(I(R/fR))\) of the hypersurface section. It can therefore be used to study questions involving these multiplicities. For example, dividing \eqref{eq-Phi-ineq} by $a^{d-1}$ and letting $a \to \infty$, we obtain
    \begin{equation}\label{eq-eR-eC-ineq}
        \overline{v}_I(f)\,e_R(I)\le e_{R/fR}(I(R/fR)).
    \end{equation}
    Integrating \eqref{eq-V-e-s=0} and using \eqref{eq-V-int-0-infty}, we obtain
    \begin{equation}\label{eq-eR-eR-alpha-beta}
        \alpha\le\frac{e_C(IC)}{e_R(I)}\le\beta,
    \end{equation} where $C=R/fR$.
    
    To characterize equality, let $S=\overline{R[IT,T^{-1}]}$ and let $Q_i$ be the exceptional prime of $S$ corresponding to $v_i$.
    Set $c_i=e(S/Q_i)$. Rees' degree formula \cite{rees-degree}, in the form given in
    \cite[Theorem~2.8 and Corollary~2.9]{polstra}, yields
    $$e_R(I)=\sum_{i=1}^N c_i v_i(I),\quad e_C(IC)=\sum_{i=1}^N c_i v_i(f).$$
    Therefore, $$\frac{e_C(IC)}{e_R(I)}=\frac{1}{e_R(I)} \sum_{i=1}^Nc_i v_i(I)\frac{v_i(f)}{v_i(I)}.$$
    That is, $\frac{e_C(IC)}{e_R(I)}$ is a weighted average of $\frac{v_i(f)}{v_i(I)}$ with positive weights $c_i v_i(I)$. Equality in either bound in \eqref{eq-eR-eR-alpha-beta} holds if and only if $\alpha=\beta$. In this case \eqref{eq-V-e-s=0} gives
    $$V(s)=e_C(IC)(1-\alpha s)_+^r\qquad(s\ge 0).$$

    In particular, take $R=k[[x_1,\dots,x_d]],\ \chara k=0$, $I$ an $\m$-primary ideal of $R$. Take $R_d=R,\ R_{i-1}=R_i/l_i$, where $l_i$ are general linear forms. Let $\m_i$ denote the maximal ideal of $R_i$, and $I_i=IR_i.$ Let $\mathcal L_i(I):=\frac{1}{\overline{v}_{I_i}(\mathfrak m_i)}$ denote the \(i\)-th sectional Łojasiewicz exponent of \(I\), where $\overline{v}_{I_i}(\mathfrak m_i)=\min_{0 \ne g \in \m_i}\overline{v}_{I_i}(g)$. \eqref{eq-eR-eC-ineq} immediately gives
    $$e_{R_i}(I_i) \le \frac{e_{R_{i-1}}(I_{i-1})}{\overline{v}_{I_i}(l_i)} \le \mathcal L_i(I)\,e_{R_{i-1}}(I_{i-1})$$ for $2\le i\le d.$
    Multiplying the inequalities and noting that \(e_{R_1}(I_1)=\mathcal L_1(I)\), we obtain
    $$e_R(I)\le\prod_{i=1}^{d}\mathcal L_i(I).$$ This gives another proof of Hickel's inequality, see \cite[Theorem 1.1]{Hickel} and \cite[Section 1]{Hickel-Teissier}.
\end{remark}

For a Noetherian local ring $(R,\m)$ of positive characteristic, Taylor studied the limit defining \(h_s(I,J;R)\) for \(\mathfrak m\)-primary ideals \(I,J\) in his work on \(s\)-multiplicity \cite{e-and-eHK}. Meng and Mukhopadhyay \cite{Meng} used the name $h$-functions and developed the theory. They extended the definition to arbitrary pairs of ideals whose sum is $\mathfrak m$-primary. In positive characteristic, $\Phi(s)$ has a connection with the $h$-function.
\begin{corollary}
    Suppose $\chara R=p>0$. For $a>0$, by \cite{Meng}, the $h$-function of $(I,(f))$ is given by
    $$h_a(I,(f);R)=\lim_{q=p^e\to\infty}\frac{\ell_R(R/(I^{\lceil aq\rceil}+(f^q)))}{q^d}. $$
    Then $$h_a(I,(f);R)=\Phi(a;I,f).$$
    Consequently, $h_a(I,(f);R) \in \mathrm{C}^1((0,\infty))$ as a function of $a$. In particular, 
    $$\begin{aligned}
 h_a(I,(f);R)&=e_R(I)a^d/d! &&(0<a\le\overline{v}_I(f)),\\
 h_a(I,(f);R)&<e_R(I)a^d/d! &&(a>\overline{v}_I(f)).
 \end{aligned}$$
\end{corollary}
\begin{proof}
    Take $m=q=p^e$ in \eqref{eq-def-Phi}, then $$\Phi(a;I,f)=\lim_{q\to\infty} \frac{\ell_R(R/(I^{\lceil aq \rceil}+(f^{q})))}{q^d}=h_a(I,(f);R). $$ The other results follow from Proposition \ref{prop-V} and Proposition \ref{prop-support-V}.
\end{proof}

\section{Multiplicities and BCM-thresholds in mixed characteristic}\label{section-mixed}

Throughout this section, let $(R,\mathfrak m)$ be a Noetherian complete local domain of mixed characteristic $(0,p)$ and dimension $d \ge 1$, let $R^+$ denote its absolute integral closure, and let $B$ be a perfectoid (balanced) big Cohen-Macaulay $R^+$-algebra. For each system of parameters $x_1,\ldots,x_d$ of $R$,
the balanced big Cohen-Macaulay condition is
$$\mathfrak m B\ne B,\qquad ((x_1,\ldots,x_{i-1})B:_B x_i)=(x_1,\ldots,x_{i-1})B \quad(1\le i\le d).$$ Throughout this paper, the term “big Cohen–Macaulay algebra” refers to a balanced big Cohen–Macaulay algebra.
Andr\'e \cite[Theorem 0.7.1]{Andre-BCM} proved the existence of balanced big Cohen-Macaulay algebras in mixed characteristic. For a complete Noetherian local domain $R$ of mixed characteristic $(0,p)$, Bhatt, Ma, Patakfalvi, Schwede, Tucker, Waldron, and Witaszek \cite[Theorem 2.5]{Bhatt-R+} provided an explicit example by showing that the $p$-adic completion $\widehat{R^+}_p$ of the absolute integral closure $R^+$ is a balanced big Cohen-Macaulay $R^+$-algebra. Note that for a complete local domain \(R\) of equal characteristic zero, there exists a big Cohen–Macaulay \(R^+\)-algebra \cite[Corollary 5.2]{BCM-0}, and in characteristic \(p>0\) one may take \(R^+\) itself \cite[Theorem 1.1]{R+-bcm}.

For an ideal $L\subset R$ and $t\ge0$, the strict fractional power of \cite[Definition 3.8]{BCM-threshold} is
\begin{equation}\label{eq-def-LR+>t}
    (LR^+)_{>t}=\bigcup_{\substack{a,b \in \mathbb{Z}_{\ge 1}\\b/a>t}} \{y\in R^+: y^a\in\overline{L^bR^+}\}.
\end{equation}
Fix a perfectoid balanced big Cohen-Macaulay $R^+$-algebra $B$. For nonzero proper ideals \(L,J\subset R\) with \(L\subseteq\sqrt J\), the BCM-threshold of $L$ with respect to $J$ along $B$ \cite[Definition 4.1]{BCM-threshold} is $$c_B^J(L)=\inf\{t\geq 0:(LR^+)_{>t}\subseteq JB\}.$$

The purpose of this section is to show
\begin{theorem}\label{thm-bcm-eI-eJ}
Let $L$ be an $\m$-primary ideal and $J$ be a parameter ideal of $R$. For every perfectoid big Cohen-Macaulay $R^+$-algebra $B$, we have
$$e_R(J) \le \left(\frac{c^J_B(L)}{d}\right)^d e_R(L).$$
\end{theorem}

\begin{theorem}\label{thm-bcm-eI-eJ-eq}
    Under the hypotheses of Theorem \ref{thm-bcm-eI-eJ}, the equality holds if and only if $\overline{J^a}=\overline{L^b}$ for some integers $a,b \ge 1$. In that case, we have $c^J_B(L)=\frac{bd}{a}$.
\end{theorem}

We begin with a lemma that gives an equivalent characterization of BCM-thresholds.
\begin{lemma}\label{lemma-bcm-c}
    Fix $L,J,B$ in Theorem \ref{thm-bcm-eI-eJ}. For $c>0$, consider the condition
    \begin{equation}\label{condition-BCM-c}
        \mathrm{for\ every\ integer\ }q \mathrm{\ sufficiently\ large\ and\ every\ }z \in L^{\lceil cq \rceil}R^+,\ z^{\frac{1}{q}} \in JB.
    \end{equation}
    Then $c^J_B(L)=\inf\{c>0:c \text{\ satisfies\ \eqref{condition-BCM-c}} \}$. 
\end{lemma}
\begin{proof}
    If $c>c^J_B(L)$, choose $c^J_B(L)<t<c$. Then $z \in L^{\lceil cq \rceil}R^+$ implies $z^{\frac{1}{q}} \in (LR^+)_{>t} \subseteq JB$. Hence $c$ satisfies \eqref{condition-BCM-c}.

    Conversely, if $c$ satisfies \eqref{condition-BCM-c}, take $0 \neq y \in (LR^+)_{>c}$. We will show $y \in JB$, which yields $c \ge c^J_B(L)$.

    By \cite[Lemma 2.3, Remark 3.7]{BCM-threshold}, there exist integers $a,b$ such that $\frac{b}{a}>c$ and a module-finite extension of domains $R \subseteq S \subseteq R^+$ containing $y$ such that $y^a \in \overline{L^bS}$. Then $L^bS$ is a reduction of $L^bS+(y^a)$, hence there exists $k \ge 0$ such that, for every $n \ge k$, $y^{an}\in (L^bS)^{n-k}(L^bS+(y^a))^k \subseteq L^{b(n-k)}S$. Taking $n$ sufficiently large such that $b(n-k) \ge \lceil can \rceil$ and writing $q=an$, we get $y^q \in L^{\lceil cq \rceil}S \subseteq L^{\lceil cq \rceil}R^+$. \eqref{condition-BCM-c} implies $y \in JB$.
\end{proof}

\begin{proposition}\label{prop-bcm-eI-eJ-c}
    Fix $L,J,B$ in Theorem \ref{thm-bcm-eI-eJ}. Let $c>0$ satisfy \eqref{condition-BCM-c}. Then
    $$e_R(J) \le (\frac{c}{d})^d e_R(L).$$
\end{proposition}
\begin{proof}
    $R$ is a complete local domain. By \cite[Theorem 4.3.4]{Integral-closure-ideal}, the normalization $S$ of $R$ is a finite $R$-module. Moreover, $S$ is a complete local domain, $S^+=R^+$, and $B$ is perfectoid big Cohen-Macaulay over $S$ by \cite[Lemma 2.10]{BCM-threshold}. We have
    \begin{equation}\label{eq-bcm-normalization-c}
        (LS)^n S^+=L^n R^+,\ (JS)B=JB,
    \end{equation}
    and
    \begin{equation}\label{eq-extension-e}
        [k(S):k(R)]e_S(KS)=\lim_{n\to\infty}\frac{d!\ell_R(S/K^nS)}{n^d}=[\Frac(S):\Frac(R)]e_R(K)
    \end{equation}
    for $K=L$ or $J$ by \cite[Theorem 11.2.7]{Integral-closure-ideal}. Here $k(R),k(S)$ are residue fields of $R,S$. Therefore, we may assume $R$ is normal.

    We use induction on $d$. If $d=1$, $R$ is a discrete valuation ring with a uniformizer $\pi$. Write $J=(\pi^a),\ L=(\pi^b)$. Then $a=e_R(J),\ b=e_R(L)$. Take $z=\pi^{b\lceil cq \rceil} \in L^{\lceil cq \rceil}R^+$. Condition \eqref{condition-BCM-c} implies $z^{\frac{1}{q}}=\pi^{\frac{b\lceil cq \rceil}{q}} \in JB=\pi^a B$. That is, $\pi^{b\lceil cq \rceil} \in \pi^{aq}B$. If $bc<a$, for $q$ sufficiently large, $b\lceil cq \rceil<aq$. Then $1 \in \pi^{aq-b\lceil cq \rceil}B$, a contradiction. Thus, $bc \ge a$. The case $d=1$ holds.

    Suppose $d \ge 2$. Put $r=d-1$. By Lemma \ref{lemma-f-exists}, we can write $J=(f,g_1,\dots,g_r)$ such that $C=R/fR$ is reduced and equidimensional, and $p$ is not contained in any minimal prime of $fR$. For each minimal prime $P$ of $fR$, $(D,\m_D)=(R/P,\m/P)$ is a complete local domain of mixed characteristic $(0,p)$ and dimension $r$. $JD=(g_1,\dots,g_r)D$ is $\m_D$-primary. By the lying over theorem \cite[Theorem 2.2.2]{Integral-closure-ideal}, we can choose $P^+ \in \Spec R^+$ such that $P^+ \cap R=P$. Then we have $D=R/P \hookrightarrow R^+/P^+$. $R^+/P^+$ is in fact the absolute integral closure of $R/P$ by \cite[proof of Theorem A.4]{Ma-abs-closure}. Write $D^+=R^+/P^+$. Again by \cite[Theorem A.4]{Ma-abs-closure}, there exist a perfectoid big Cohen--Macaulay $D^+$-algebra $B_D$ and a map $B\to B_D$ compatible with the quotient
    map $R^+\twoheadrightarrow D^+$.
    
    Fix integers $m \ge 1$ and $0 \le j <\frac{m}{c}$. Write $K=(L^m:_R f^j)$.
    \begin{claim}
        $\frac{c}{m}$ satisfies \eqref{condition-BCM-c} for ideals $KD,JD$ in $D$. That is, for every $q$ sufficiently large and every $a \in (KD)^{\lceil \frac{c}{m}q \rceil}D^+,\ a^{\frac{1}{q}} \in JB_D$.
    \end{claim}
    \begin{proof}[Proof of the claim]
        Write $b_q=\lceil\frac{cq}{m}\rceil$. For $a\in K^{b_q}D^+$, choose a lift $\widetilde a\in K^{b_q}R^+$. Since $f^jK\subseteq L^m$ and $jb_q/q \to jc/m<1$ as $q\to \infty$, we obtain $f^{jb_q}\widetilde a\in L^{mb_q}R^+\subseteq L^{\lceil cq\rceil}R^+ $ for $q$ sufficiently large. \eqref{condition-BCM-c} then gives 
        $$(f^{\frac{1}{q}})^{jb_q}\widetilde a^{\frac{1}{q}}\in JB=(f,g_1,\ldots,g_r)B.$$ There exists $h \in B$ such that $(f^{\frac{1}{q}})^{jb_q}\widetilde a^{\frac{1}{q}}\equiv fh$ modulo $(g_1,\dots,g_r)B$. Since $\frac{jb_q}{q} \to \frac{jc}{m}<1$, we have $(f^{\frac{1}{q}})^{jb_q}(\widetilde a^{\frac{1}{q}}-(f^{\frac{1}{q}})^{q-jb_q}h) \equiv 0$. Multiplying by \((f^{1/q})^{q-jb_q}\) gives $f(\widetilde a^{\frac{1}{q}}-(f^{\frac{1}{q}})^{q-jb_q}h) \equiv 0$. Since $B$ is big Cohen-Macaulay, $f$ is a nonzerodivisor in $B/(g_1,\dots,g_r)B$. Thus, $\widetilde a^{\frac{1}{q}}-(f^{\frac{1}{q}})^{q-jb_q}h \in (g_1,\dots,g_r)B$ and $\widetilde a^{\frac{1}{q}} \in ((f^{\frac{1}{q}})^{q-jb_q},g_1,\dots,g_r)B$. After applying the map \(B\to B_D\), $f$ vanishes along $R^+ \to D^+ \to B_D$. Since $D^+$ is a domain, $f^{\frac{1}{q}}$ vanishes along $R^+ \to D^+ \to B_D$, hence vanishes along $R^+ \to B \to B_D$. Therefore, $a^{\frac{1}{q}} \in JB_D$.
    \end{proof}
    
    If $KD=D$, take $a=1$ in the claim, then $1 \in JB_D$, a contradiction. Hence $L^mD \subseteq KD \subseteq \m_D$ and $KD$ is $\m_D$-primary. The induction hypothesis on $r$ then gives 
    $$e_D(KD)\ge (\frac{r}{c/m})^r e_D(JD). $$ Since $C$ is reduced and equidimensional, for $P \in \Min_R(fR),$ $P$ is a minimal prime of $C$, $C_P$ is a field, and $\ell_{C_P}(C_P)=1$. Here we identify each \(P\in\operatorname{Min}_R(fR)\) with its image in \(C\). Then we have
    \begin{equation}
    \begin{aligned}
        e_C(KC)&=\sum_{P \in \Min_R(fR)} \ell_{C_P}(C_P)e_{C/P}(K(C/P)) \\
        &=\sum_{P \in \Min_R(fR)} e_{C/P}(K(C/P))\\
        &\ge (\frac{rm}{c})^r \sum_{P \in \Min_R(fR)} e_{C/P}(J(C/P))\\
        &=(\frac{rm}{c})^r e_C(JC)=(\frac{rm}{c})^r e_R(J).
    \end{aligned}
    \end{equation}
    The last equality is from \cite[Theorem 14.11]{Matsumura-commutative} since $J=(f,g_1,\dots,g_r)$ is a parameter ideal. Therefore, we get
    $$e_C((L^m:_R f^j)C)\ge (\frac{rm}{c})^r e_R(J)$$ for $0 \le j<\frac{m}{c}$. For $0 \le s <\frac{1}{c}$, take $j=\lfloor ms \rfloor$. Then 
    $$V(s;L,f)=\lim_{m\to\infty}\frac{e_C((L^m:_R f^{\lfloor ms\rfloor})C)}{m^r} \ge(\frac{r}{c})^r e_R(J). $$
    Let $s \to \frac{1}{c}$. Since $V(s)$ is continuous, we have
    $$(\frac{r}{c})^r e_R(J)\le V(1/c)\le \frac{r^r c}{d^d}e_R(L)$$ by \eqref{eq-max-V} in Proposition \ref{prop-V}. That is, $$e_R(J) \le (\frac{c}{d})^d e_R(L).$$
\end{proof}

\begin{proof}[Proof of Theorem \ref{thm-bcm-eI-eJ}]
    For each $c>c_B^J(L)$, Proposition \ref{prop-bcm-eI-eJ-c} gives
$c\ge d(e_R(J)/e_R(L))^{\frac{1}{d}}$. By Lemma \ref{lemma-bcm-c}, taking the infimum over $c$ gives
$c^J_B(L)\ge d(e_R(J)/e_R(L))^{\frac{1}{d}}$, also when $c_B^J(L)=\infty$.
\end{proof}

\begin{proof}[Proof of Theorem \ref{thm-bcm-eI-eJ-eq}]
    For the normalization $S$ of $R$, $\frac{e_S(JS)}{e_S(LS)}=\frac{e_R(J)}{e_R(L)}$ by the proof of Proposition \ref{prop-bcm-eI-eJ-c}, $c^{JS}_B(LS)=c^J_B(L)$ by \eqref{eq-bcm-normalization-c} and Lemma \ref{lemma-bcm-c}. Moreover $\overline{KS}\cap R=\overline K$ for every ideal $K$. Indeed, if $x\in\overline{KS}\cap R$, then $xt$ is integral over $S[Kt]$,
    which is integral over $R[Kt]$. Hence $x\in\overline K$. Therefore, we may assume that $R$ is normal.

    First, suppose the equality in Theorem \ref{thm-bcm-eI-eJ} holds. Put $c_0=c^J_B(L)=d(\frac{e_R(J)}{e_R(L)})^{\frac{1}{d}}$. If $d=1$, then $c_0=\frac{\mathrm{ord} (J)}{\mathrm{ord}(L)}$. Thus, for every $\frac{b}{a}=c_0$, $J^a=L^b$.

    For $d \ge 2$, put $r=d-1$. Fix $y \in J \backslash \m J$ and choose $f \in y+\m J$ as in the proof of Proposition \ref{prop-bcm-eI-eJ-c} by Lemma \ref{lemma-f-exists}. Since $$(\frac{r}{c})^r e_R(J)\le V(1/c;L,f)\le \frac{r^r c}{d^d}e_R(L)$$ by Proposition \ref{prop-bcm-eI-eJ-c}, letting $c \rightarrow c_0$ from above continuously, we have
    $$V(\frac{1}{c_0};L,f)=\frac{r^rc_0}{d^d}e_R(L).$$ That is, $V(\frac{1}{c_0})$ attains its upper bound in \eqref{eq-max-V}. By Proposition \ref{prop-V}, putting $t=\frac{1}{c_0}$, we have
    $$H(s)=H(t)\left(\frac{dt-s}{rt}\right)_+$$ for all $s>0$. Thus, by Proposition \ref{prop-support-V}, $\sup\{s>0:V(s)>0\}=dt=\frac{d}{c_0}=1/\overline{v}_L(f)$. This gives $\overline{v}_L(f)=\frac{c_0}{d}$. Then there exists a Rees valuation $v_0$ such that $\frac{v_0(f)}{v_0(L)}=\frac{c_0}{d}$ and for every Rees valuation $v$ of $L$, $\frac{v(f)}{v(L)} \ge \frac{c_0}{d}$. This shows that $\frac{c_0}{d}$ is a rational number. For each Rees valuation $v$ of $L$, we can choose a generator $y$ of $J$ such that $v(y)=v(J)$ and choose $f \in y+\m J$ as above. Then $v(f)=v(y)=v(J)$ since $v(f-y)>v(y)$ and it follows $\frac{v(J)}{v(L)} \ge \frac{c_0}{d}$ for every $v$. Therefore, for each $a,b \in \mathbb{Z}_{\ge 1}$ such that $\frac{c_0}{d}=\frac{b}{a}$, we have $\frac{v(J)}{v(L)}\ge \frac{b}{a}$ and hence $v(J^a) \ge v(L^b)$, which implies $J^a \subseteq \overline{L^b}$. But $c_0^de_R(L)=d^de_R(J)$ implies $e_R(J^a)=a^d e_R(J)=b^d e_R(L)=e_R(\overline{L^b})$. Rees's theorem \cite[Theorem 11.3.1]{Integral-closure-ideal} forces $\overline{J^a}=\overline{L^b}$.

    Conversely, suppose that $\overline{J^a}=\overline{L^b}$. Since $B$ is perfectoid, $R^+\to B$ extends to $\widehat{R^+}_{p}\to B$, so $B$ inherits the Brian\c{c}on--Skoda property
    of $\widehat{R^+}_p$ and hence $c^J_B(J)=d$ by \cite[Definition 4.3, Lemma 4.5]{BCM-threshold}. Moreover, \cite[Lemma 4.2]{BCM-threshold} gives $c^J_B(\overline{K})=c^J_B(K),\ c^J_B(K^n)=\frac{1}{n}c^J_B(K)$ for every $\m$-primary ideal $K$. Then we have
    $$\frac{c_B^J(L)}b=c_B^J(L^b)=c_B^J(J^a)=\frac{c^J_B(J)}{a}=\frac da. $$ At the same time, $$b^d e_R(L)=e_R(L^b)=e_R(J^a)=a^d e_R(J).$$ Putting together, we get $$e_R(J) = \left(\frac{c^J_B(L)}{d}\right)^d e_R(L).$$
\end{proof}

Let $(R,\mathfrak m)$ be a Noetherian local ring of residue characteristic $p>0$, $J$ be an $\mathfrak m$-primary ideal. If $R$ is a domain, let \(R^+\) denote its absolute integral closure. The extended plus closure $J^{\epf}$ of $J$ is given by
$$u\in J^{\mathrm{epf}} \quad\Longleftrightarrow\quad \exists\, c\in R\backslash \{0\},\ \forall l\ge1,\ c^{\frac{1}{l}}u\in JR^+, $$ see \cite[Definition 2.3]{ma-epf}. In general, write $D_P=R/P$ for each $P \in \Min(R)$, $\pi_P:R \rightarrow D_P$ the quotient map. The extended plus closure is given by
\begin{equation}\label{eq-epf-def}
    J^\epf=\bigcap_{P \in \Min(R)} \pi_P^{-1}((JD_P)^\epf).
\end{equation}
 
Then we obtain a version of Theorem \ref{thm-bcm-eI-eJ} that does not involve BCM-thresholds.

 \begin{theorem}\label{thm-mix-main}
     Let $(R,\mathfrak m)$ be a Noetherian complete local domain of mixed characteristic $(0,p)$ and dimension $d \ge 1$. Let $I$ be an $\m$-primary ideal and $J$ be a parameter ideal of $R$. If $I^M\subseteq J^{\mathrm{epf}}$ for some integer $M \ge 1$, then 
     $$e_R(J) \le (\frac{M+d-1}{d})^d e_R(I+J) \le (\frac{M+d-1}{d})^d e_R(I). $$
 \end{theorem}
\begin{proof}
    By \cite[proof of Theorem F]{ma-perfectoid-signature}, there exists a perfectoid big Cohen-Macaulay $R^+$-algebra $B$, such that $J^{\epf} \subseteq JB \cap R$. Note that although \cite[Theorem~F]{ma-perfectoid-signature} assumes that the residue field is perfect, the proof of \cite[Theorem~F, $(c)\Rightarrow(b)$ ]{ma-perfectoid-signature} applies without this assumption and yields the existence of such $B$. Then $(I+J)^M \subseteq I^M+J \subseteq JB \cap R$. We will show $c^J_B(I+J) \le M+d-1$.

    As in the proof of Proposition \ref{prop-bcm-eI-eJ-c}, we may assume that \(R\) is normal. By \cite[Theorem 3.1]{reduction}, there exists a finite free local unramified extension \(T\) of \(R\) such that \((I+J)T\) admits a reduction \(Q\) that is a parameter ideal. The extension is finite étale, so \(T\) is a normal local domain and may be chosen inside \(R^+\). In particular, \(T^+=R^+\). 

    For $y\in((I+J)R^+)_{>M+d-1}$, we have $y \in \overline{(I+J)^{M+d-1}S}=\overline{Q^{M+d-1}S}$ in a finite extension $T \subseteq S \subseteq R^+$ (take $S=T[y]$ for example). By the Briançon–Skoda theorem \cite[Corollary 5.1]{Skoda}, $y\in Q^M\widehat{S^+}_{p}$. Under
    $\widehat{S^+}_{p}=\widehat{R^+}_{p}\to B$ we get $$((I+J)R^+)_{>M+d-1}\subseteq Q^MB\subseteq(I+J)^MB\subseteq JB .$$ This proves $c_B^J(I+J)\le M+d-1$. Theorem \ref{thm-bcm-eI-eJ} applied to $L=I+J$ finishes the proof.
\end{proof}

\section{Proof of the main theorem}\label{section-main}
Let \(R\) be a Noetherian ring of arbitrary characteristic and let \(K\subseteq R\) be an ideal. If \(R\) is a domain, let \(R^+\) denote the absolute integral closure of \(R\). The plus closure of \(K\) is \(K^+=KR^+\cap R\). In general, write $D_P=R/P$ for each $P \in \Min(R)$, $\pi_P:R \rightarrow D_P$ the quotient map. The plus closure is given by
 \begin{equation}\label{eq-plus-closure-def}
     K^+=\bigcap_{P \in \Min(R)} \pi_P^{-1}((KD_P)^+).
 \end{equation}

In this section, we will prove the following main result.

\begin{theorem}\label{thm-main}
    Let $(R,\mathfrak m,k)$ be a Noetherian local ring of dimension $d\ge1$, let $I$ be an $\mathfrak m$-primary ideal, $J$ be a parameter ideal, and let $M\ge1$ be an integer. Suppose that one of the following holds.
\begin{enumerate}
 \item[\textup{(i)}] $I^M\subseteq J^+$.
 \item[\textup{(ii)}] $R$ has equal characteristic $p>0$ and $I^M\subseteq J^*$, where $J^*$ denotes the tight closure.
 \item[\textup{(iii)}] $R$ has mixed characteristic $(0,p)$, and $I^M\subseteq J^{\mathrm{epf}}$,
 where $J^{\mathrm{epf}}$ denotes the extended plus closure in sense of \eqref{eq-epf-def}.
\end{enumerate}
Then
$$e_R(J)\le \left(\frac{M+d-1}{d}\right)^d e_R(I+J)
       \le \left(\frac{M+d-1}{d}\right)^d e_R(I). $$
\end{theorem}

The positive characteristic case closely parallels the mixed characteristic case treated in Section \ref{section-mixed}. We begin with the following Proposition.

\begin{proposition}\label{prop-frob-c-e_J}
    Let $(R,\m)$ be a Noetherian complete local domain of dimension $d\ge1$ and equicharacteristic $p>0$. Let $L$ be an $\m$-primary ideal and $J$ be a parameter ideal. Let $c>0$ satisfy the following condition
    \begin{equation}\label{condition-frobenius-c}
        \mathrm{for\ every\ }q=p^e \mathrm{\ sufficiently\ large,\ } L^{\lceil cq \rceil} \subseteq J^{[q]}R^+.
    \end{equation}
    Then 
    $$e_R(J) \le (\frac{c}{d})^d e_R(L).$$
\end{proposition}
\begin{proof}
    As in the proof of Proposition \ref{prop-bcm-eI-eJ-c}, we may assume that \(R\) is normal. We use induction on $d$. If $d=1$, $R$ is a discrete valuation ring with uniformizer $\pi$. Write $J=(\pi^a),\ L=(\pi^b)$. Then $a=e_R(J),\ b=e_R(L)$. Condition \eqref{condition-frobenius-c} implies $\pi^{b\lceil cq \rceil} \in \pi^{aq} R^+$. This yields $b \lceil cq \rceil \ge aq$. Letting $q \to \infty$, we get $bc \ge a$. The case $d=1$ holds. 

    Suppose $d\ge 2$ and put $r=d-1$. By Lemma \ref{lemma-f-exists}, we can write $J=(f,g_1,\dots,g_r)$ such that $C=R/fR$ is reduced and equidimensional. For each minimal prime $P$ of $fR$, $(D,\m_D)=(R/P,\m/P)$ is a complete local domain of equicharacteristic $p>0$ and dimension $r$. $JD=(g_1,\dots,g_r)D$ is $\m_D$-primary. As in the proof of Proposition \ref{prop-bcm-eI-eJ-c}, we may take the absolute integral closure $D^+=R^+/P^+$ of $D$.

    Fix integers $m \ge 1$ and $0 \le j <\frac{m}{c}$. Write $K=(L^m:_R f^j)$.
    \begin{claim}
        $\frac{c}{m}$ satisfies \eqref{condition-frobenius-c} for ideals $KD,JD$ in $D$. That is, for every $q=p^e$ sufficiently large, $(KD)^{\lceil \frac{c}{m}q \rceil} \subseteq (JD)^{[q]}D^+$ .
    \end{claim}
    \begin{proof}[Proof of the claim]
        Write $b_q=\lceil\frac{cq}{m}\rceil$.  Since $f^jK\subseteq L^m$, we have 
        $$f^{jb_q}K^{b_q} \subseteq L^{mb_q} \subseteq L^{\lceil cq \rceil} \subseteq (f^q,g_1^q,\dots,g_r^q)R^+.$$ The last containment is from condition \eqref{condition-frobenius-c}. By \cite[Theorem 1.1]{R+-bcm}, $R^+$ is a big Cohen-Macaulay $R$-algebra and hence $f$ is a nonzerodivisor in $R^+/(g_1^q,\dots,g_r^q)R^+$. As in the proof of the claim in Proposition \ref{prop-bcm-eI-eJ-c}, we get $K^{b_q} \subseteq (f^{q-jb_q},g_1^q,\dots,g_r^q)R^+$ since $q>jb_q$ for $q$ sufficiently large. Taking images in $D^+$, we get $(KD)^{b_q} \subseteq (g_1^q,\dots,g_r^q)D^+=(JD)^{[q]}D^+$.
    \end{proof}

    Moreover, since $(LD)^m \subseteq KD$, $KD$ is $\m_D$-primary. Otherwise, the claim gives $1 \in (KD)^{\lceil \frac{c}{m}q \rceil} \subseteq (JD)^{[q]}D^+ \subseteq \m_D D^+$, a contradiction. The induction hypothesis on $r$ then gives 
    $$e_D(KD)\ge (\frac{r}{c/m})^r e_D(JD). $$ 
    Following the same argument as in the proof of Proposition \ref{prop-bcm-eI-eJ-c}, we obtain
    \begin{equation}\label{eq-V-longeq-mainthm}
        (\frac{r}{c})^r e_R(J)\le V(1/c)\le \frac{r^r c}{d^d}e_R(L)
    \end{equation}
    and then
    $$e_R(J) \le (\frac{c}{d})^d e_R(L).$$
\end{proof}

\begin{proof}[Proof of Theorem \ref{thm-main}]
    For each $P \in \Min \widehat{R}$ with $\dim \widehat R/P=d$, put $S=\widehat R/P$. Then $S$ is a complete local domain of $\dim d$, $JS$ is a parameter ideal of $S$. For every $\m$-primary ideal $H$ of $R$, completion preserves the multiplicity. Hence,
    $$e_R(H)=e_{\widehat R}(H\widehat R)=\sum_{P \in \Min \widehat R \\ \dim \widehat R/P=d} \ell_{(\widehat R)_P}((\widehat R)_P) e_{\widehat R/P}(H(\widehat R/P)).$$ Therefore, it suffices to prove Theorem \ref{thm-main} in $S$. 

    Fix $P \in \Min(\widehat{R} ) $ and put $\q=P \cap R$. Flat going down for $R \to \widehat{R}$ gives $\q \in \Min R$. Thus, $R/\q \hookrightarrow S$ extends to $(R/\q) \hookrightarrow (R/\q)^+ \hookrightarrow S^+$.

    For (i), $I^M \subseteq J^+$. Let $\bar I$ denote the image of $I$ in $R/\q$. \eqref{eq-plus-closure-def} gives ${\bar I}^M \subseteq (J(R/\q))^+ \subseteq J(R/\q)^+$. Then $(IS)^M=I^MS \subseteq JS^+ \cap S=(JS)^+$.

    For (ii), $I^M \subseteq J^*$. Fix $x \in I^M$. By the definition of tight closure, there exists $b \in R \backslash \cup_{\p \in \Min(R)}\p$ such that $bx^q \in J^{[q]}$ for $q=p^e$ sufficiently large. Since $\q \in \Min(R),\  b\notin \q$. Thus $b \bar{x}^{q} \in (JS)^{[q]}$, where $\bar{x}$ is the image of $x$ in $S$. This gives $(IS)^M \subseteq (JS)^*$. \cite[Theorem 5.1]{tight-cl-plus-cl} then gives $(IS)^M \subseteq (JS)^*=(JS)^+$, which reduces to (i).

    For (iii), $I^M \subseteq J^\epf$.  Take $x \in I^M$ and write $\bar x$ for its image in $R/\mathfrak q$. Then $\bar x \in (JR/\q)^\epf$. By definition, there exists $0 \neq c \in R/\q,\ c^\frac{1}{l}\bar x \in J(R/\q)^+ \subseteq JS^+$ for every $l \ge 1$. Then $(IS)^M \subseteq (JS)^\epf$. If $p \ne 0$ in $S$, then $S$ has mixed characteristic. Theorem \ref{thm-mix-main} gives the proof. If $p=0$ in $S$, then $S$ has equicharacteristic $p>0$. By \cite[Proposition 2.11]{ma-epf}, $(JS)^\epf=(JS)^*$. It reduces to (ii), then to (i).

    Therefore, it remains to prove Theorem \ref{thm-main} when $R$ is a complete local domain and $I^M \subseteq J^+$. Write $I^M=(x_1,\dots,x_t),\ J=(y_1,\dots,y_d)$. For each $i$, write $x_i=\sum_{j=1}^d a_{ij}y_j$, $a_{ij} \in R^+$. Set $T=R[a_{ij}]_{1 \le i \le t,\  1 \le j \le d} \subseteq R^+$. Then $T$ is a finite $R$-algebra. Moreover, $T$ is a complete local domain of dimension $d$, $JT$ is a parameter ideal of $T$ and $I^MT \subseteq JT$. For every $\m$-primary ideal $K$ of $R$, we have $$[k(T):k(R)]e_T(KT)=[\Frac T:\Frac R]e_R(K).$$ Take $K=J,I+J$ respectively, we get
    $$\frac{e_R(J)}{e_R(I+J)}=\frac{e_T(JT)}{e_T((I+J)T)}.$$ Replacing $(R,I,J)$ by $(T,IT,JT)$, we may assume that $R$ is a complete local domain and $I^M \subseteq J$.

    \textit{Mixed characteristic.} This case has been proved in Theorem \ref{thm-mix-main} since $I^M \subseteq J \subseteq J^\epf$.

    \textit{Positive characteristic.} As in the proof of Theorem \ref{thm-mix-main}, after passing to a suitable module-finite extension domain inside \(R^+\), we may assume that \(R\) is normal and that \(I+J\) admits a reduction \(Q\) that is a parameter ideal. Then $Q^M \subseteq J$. By Proposition \ref{prop-frob-c-e_J}, it remains to show $M+d-1$ satisfies condition \eqref{condition-frobenius-c} for ideals $Q,J$. Write $Q=(x_1,\dots,x_d)$. Let $\mathbf{x}^\alpha=x_1^{\alpha_1} \dots x_d^{\alpha_d} \in Q^{(M+d-1)q}$ be a monomial generator of $Q^{(M+d-1)q}$. Then $\sum_{i=1}^d \alpha_i=(M+d-1)q$. This yields $\sum_{i=1}^d \lfloor\frac{\alpha_i}{q} \rfloor >M-1$. Since the left-hand side is an integer, we get $\sum_{i=1}^d \lfloor\frac{\alpha_i}{q} \rfloor \ge M$. Therefore,
    \begin{equation}\label{eq-Q^q-monomial}
        Q^{(M+d-1)q} \subseteq (Q^M)^{[q]} \subseteq J^{[q]},
    \end{equation}
    as desired.

    \textit{Equal characteristic zero.} Following \cite{lech-dim-3}, we will pass from characteristic zero to positive characteristic by using Artin approximation. Fix a coefficient field $k$ of $R$. Since $k$ has characteristic zero, it is infinite. Hence $I+J$ has a reduction $Q$ that is a parameter ideal. Write $$Q=(x_1,\dots,x_d),\ J=(y_1,\dots,y_d),\ \m=(z_1,\dots,z_s).$$ Introduce indeterminates \(X_1,\ldots,X_d,Y_1,\ldots,Y_d,Z_1,\ldots,Z_s\) over \(k\), and write $$T=(X_1,\ldots,X_d,Y_1,\ldots,Y_d,Z_1,\ldots,Z_s).$$ Since $R$ is $\m$-adic complete, the map $X_i \to x_i,\ Y_i \to y_i,\ Z_j \to z_j$ gives a surjection $k[[T]] \twoheadrightarrow R $. Write $R=k[[T]]/(F_1,\dots,F_t)$. 

    The containments $Q^M \subseteq J$ and $\m^a \subseteq Q \cap J$ for some $a$, which ensure $Q,J$ are $\m$-primary, can be expressed by finitely many equations. For $\alpha=(\alpha_1,\dots,\alpha_d) \in \mathbb{N}^d$, $\beta \in \mathbb{N}^{2d+s}$, write $|\alpha|=\sum_{i=1}^d \alpha_i,\ |\beta|=\sum_{i=1}^{2d+s} \beta_i$. The equations are
    \begin{equation}\label{eq-record-contain}
        \begin{aligned}
            Q^M \subseteq J \quad &\Leftrightarrow \quad X^{\alpha}=\sum_{j=1}^d a_{\alpha j}Y_j+\sum_{u=1}^t b_{\alpha u}F_u, \ \ |\alpha|=M,\\
            \m^a \subseteq Q \quad &\Leftrightarrow \quad T^{\beta}=\sum_{j=1}^d c_{\beta j}X_j+\sum_{u=1}^t g_{\beta u}F_u, \ \ |\beta|=a, \\
            \m^a \subseteq J \quad &\Leftrightarrow \quad T^{\beta}=\sum_{j=1}^d c'_{\beta j}Y_j+\sum_{u=1}^t g'_{\beta u}F_u, \ \ |\beta|=a, \\
        \end{aligned}
    \end{equation}
    where all the coefficients $a_{\alpha j}, b_{\alpha u}, \dots \in k[[T]]$.
    Write $\mathbf{x}=(x_1,\dots,x_d),\ \mathbf{y}=(y_1,\dots,y_d)$. For $\mathbf{u}=\mathbf{x}$ or $\mathbf{y}$, let $H_i(\mathbf{u};R)$ be the $i$-th homology module of the Koszul complex $K_\bullet(\mathbf{u};R)$. Then
    \begin{equation}\label{eq-koszul-e}
        e_R(Q)=\sum_{i=0}^d (-1)^i \ell_R(H_i(\mathbf{x};R)), \quad e_R(J)=\sum_{i=0}^d (-1)^i \ell_R(H_i(\mathbf{y};R)) 
    \end{equation}
    by \cite[Theorem 4.7.6]{cohen-macaulay-ring}. By \cite[Section 5.1]{lech-dim-3}, we may add equations specifying the two Koszul complexes and the lengths of their homology modules in every degree. The equational descriptions of a finite-length module and of a finite complex with its homology are given in \cite[Appendix, p. 12, (7)–(8)]{record-koszul}. Adding these equations together with \eqref{eq-record-contain}, we get finitely many equations $(\star)$ recording $Q^M \subseteq J,$ $\m^a \subseteq Q \cap J$ and $e_R(Q),e_R(J)$, with a solution $a_{\alpha j}, b_{\alpha u},\dots$ in $k[[T]]$. 

    Regard \(F_1,\ldots,F_t\) as unknowns in \((\star)\), together with the coefficients $a_{\alpha j},\dots$ in $(\star)$ . By Artin approximation, the formal solution of \((\star)\) can be approximated to any prescribed order by a solution in the Henselization \((k[T]_{(T)})^h\). Since \((k[T]_{(T)})^h\) is the filtered direct limit of pointed étale neighborhoods of \(k[T]_{(T)}\), the finitely many elements of this solution and the identities they satisfy descend to one such local ring \(E\) with residue field \(k\). Let \(F_1^0,\ldots,F_t^0\in E\) denote the approximations of \(F_1,\ldots,F_t\), and set \(R_0=E/(F_1^0,\ldots,F_t^0)\). Then $R_0$ is essentially of finite type over residue field $k$. Let $\m_0$ be the maximal ideal of $R_0$. Let \(\mathbf x_0,\mathbf y_0\) be the images of \(X,Y\) in \(R_0\), and put \(Q_0=(\mathbf x_0)\) and \(J_0=(\mathbf y_0)\). By construction, we have $$Q_0^M\subseteq J_0,\ \mathfrak m_0^a\subseteq Q_0\cap J_0,$$ and for \(\mathbf u=\mathbf x,\mathbf y\) and every \(i\),
    \[\ell_{R_0}H_i(\mathbf u_0;R_0)=\ell_R H_i(\mathbf u;R).\]

    Write $R_0=C_{\n}$, where $C$ is a finitely generated $k$-algebra and $C/\n=k$. Via the quotient map \(E\twoheadrightarrow R_0=C_{\mathfrak n}\), we regard \((\star)\) and its chosen solution as defined over \(C_{\mathfrak n}\). After inverting an element of \(C\setminus\mathfrak n\), we may assume that both are defined over \(C\). By adjoining the finitely many coefficients occurring in these data, we get a finitely generated $\mathbb{Z}$-algebra $A \subseteq k$, an $A$-algebra $C_A$, and an ideal $\n_A \subset C_A$ such that $$C_A \otimes_A k=C,\ C_A/\n_A=A,$$ as well as ideals $$Q_A^M \subseteq J_A \subset C_A,\ \n_A^a \subseteq Q_A \cap J_A,\ Q_A+J_A \subseteq \n_A.$$ Write $Q_A=(\mathbf{x}_A),\ J_A=(\mathbf{y}_A)$. For $\mathbf{u}_A=\mathbf{x}_A,\mathbf{y}_A$, $\n_A^a \subseteq (\mathbf{u}_A) $ implies $\n_A^aH_i(\mathbf{u}_A;C_A)=0$. Since \(C_A/\mathfrak n_A^a\) is finite over \(A\), each \(H_i(\mathbf u_A;C_A)\) is finite over \(A\). By generic freeness, following the arguments in \cite[Section 5.2]{lech-dim-3}, we may shrink $A$ such that all the kernels and cokernels of $K_\bullet(\mathbf{x}_A;C_A)$, $K_\bullet(\mathbf{y}_A;C_A)$ are free $A$-modules, and the homologies are finite free $A$-modules. 
    
    Choose a maximal ideal $\p \subseteq A$ such that $\kappa=A/\p$ is a field of positive characteristic. Put $$C_\kappa=C_A \otimes_A \kappa, \ S=(C_\kappa)_{\n_A C_\kappa},\ \n_\kappa=\n_AC_\kappa,\  \n_S=\n_AS. $$ Let \(\mathbf x'\) and \(\mathbf y'\) denote the images of \(\mathbf x_A\) and \(\mathbf y_A\) in \(C_\kappa\), and set $$ Q'=Q_AS=(\mathbf{x}')S, \ J'=J_AS=(\mathbf{y}')S.$$ Then $S$ has equicharacteristic $p>0$, $Q',J'$ are $\n_S$-primary, $(Q')^M \subseteq (J')$. Since kernels, cokernels and homologies of $K_\bullet(\mathbf{u}_A;C_A)$ are free for $\mathbf{u}_A=\mathbf{x}_A,\mathbf{y}_A$, we have
    $$H_i(\mathbf{u}_A;C_A) \otimes_A \kappa \cong H_i(\mathbf{u}';C_\kappa)$$ for $\mathbf{u}'=\mathbf{x}',\mathbf{y}'$. Because $\n_A^aH_i(\mathbf{u}_A;C_A)=0$ for $\mathbf{u}_A=\mathbf{x}_A,\mathbf{y}_A$, $K_\bullet(\mathbf{x}';C_\kappa)$, $K_\bullet(\mathbf{y}';C_\kappa)$ are supported only at $\n_\kappa$. Therefore, 
    \[\ell_S (H_i(\mathbf u';S))=\ell_{C_\kappa} (H_i(\mathbf u';C_\kappa))=\operatorname{rank}_A H_i(\mathbf{u}_A;C_A)=\ell_{R_0}(H_i(\mathbf u_0;R_0))=\ell_R H_i(\mathbf u;R).\]
    It follows that the Euler characteristic
    $$\chi(\mathbf x';S)=e_R(Q)>0.$$ This gives $\dim S=d$. Indeed, since \(Q'\) is \(\mathfrak n_S\)-primary and is generated by \(d\) elements, \(\dim S\le d\). If \(\dim S<d\), the Koszul multiplicity formula gives \(\chi(\mathbf x';S)=0\), contradicting \(\chi(\mathbf x';S)=e_R(Q)>0\). Therefore, $e_S(Q')=e_R(Q),\ e_S(J')=e_R(J)$ by \eqref{eq-koszul-e}. Applying the results for positive characteristic to $(S,Q',J')$ finishes the proof.
\end{proof}

Taking $M=N+1$ and using $I^{N+1} \subseteq J \subseteq J^+$ gives Conjecture \ref{conj-HTW}.

In characteristic \(p>0\), the BCM-threshold $c^J_B(I)$ of Section \ref{section-mixed} agrees with the \(F\)-threshold up to tight closure when $J$ is a parameter ideal. More precisely, let \(R\) be a Noetherian local ring of characteristic \(p>0\), let \(I\) be \(\mathfrak m\)-primary, and let \(J\) be a parameter ideal. For \(q=p^e\), set
\[r^J_I(q)=\max\{n\ge 0\mid I^n\nsubseteq (J^{[q]})^*\},\quad r^J(I)=\lim_{q=p^e\to\infty}\frac{r^J_I(q)}{q},\] see \cite[Lemma 7.4, Definition 7.5]{Meng}. If $R$ is a complete local domain, then $c^J_B(I)=r^J(I)$ for every big Cohen-Macaulay $R^+$ algebra $B$. Indeed, since $J^{[q]}$ is a parameter ideal, \cite[Theorem 5.1]{tight-cl-plus-cl} and the solidity of $B$ over $R$ \cite[(6.3)]{solid} give $$(J^{[q]})^*=J^{[q]}R^+ \cap R=J^{[q]}B \cap R.$$ Thus, for \(x\in I^{r^J_I(q)}\backslash (J^{[q]})^*\), we have \(x^{1/q}\notin JB\), whereas \(x^{1/q}\in (IR^+)^{>t}\) for every \(0\le t<r^J_I(q)/q\). Hence \(c_B^J(I)\ge r^J(I)\). Conversely, fix \(t>r^J(I)\) and \(0\ne y\in (IR^+)^{>t}\). By \cite[Lemma 3.6, Remark 3.7]{BCM-threshold}, there is a module-finite extension \(R\subseteq T\subseteq R^+\) containing \(y\) such that \(\overline v_{IT}(y)>t\). Therefore, for $q=p^e$ sufficiently large, $$y^q \in I^{\lfloor tq \rfloor+1 }T \subseteq I^{r^J_I(q)+1}R^+ \subseteq J^{[q]}R^+.$$ Since Frobenius is bijective on $R^+$, this gives $y \in JR^+ \subseteq JB$.

The connection with characteristic zero comes from the correspondence between parameter test submodules and multiplier submodules. Let \(R\) be a normal local domain essentially of finite type over a field of characteristic zero, with canonical module \(\omega_R\). Let \(I\) be \(\mathfrak m\)-primary, and let \(J\) be a parameter ideal. On a log resolution \(\pi:Y\to\operatorname{Spec}R\), write \(I\mathcal O_Y=\mathcal O_Y(-F)\). The multiplier submodule and its jumping number relative to \(J\) are
\[
\mathcal J(\omega_R,I^t)=\pi_*\omega_Y(-\lfloor tF\rfloor),
\quad
\lambda^J(\omega_R,I)
=\inf\{t\ge0\mid \mathcal J(\omega_R,I^t)\subseteq J\omega_R\},
\] see \cite[Definition 4.9]{HTW}.

Let $(R_s, I_s,J_s)$ be a sufficiently general reduction to characteristic \(p>0\) at the closed point $s \in \Spec A$, where $A$ is a finitely generated $\mathbb{Z}$-algebra, and let \(\tau(\omega_{R_s},I_s^t)\) denote the parameter test submodule, see \cite[Definition 4.3(i)]{HTW}. 

Then we have
\begin{lemma}
    Let $(R_s, I_s,J_s)$ be as above. Then $$r^{J_s}(I_s)=\inf\{t\geq 0\mid \tau(\omega_{R_s},I_s^t)\subseteq J_s\omega_{R_s}\}.$$
\end{lemma}
\begin{proof}
    Write \((R,I,J)=(R_s,I_s,J_s)\) and \(q=p^e\). Since $J$ is a parameter ideal, the proof of \cite[Theorem 4.5]{HTW} gives \[
\tau(\omega_R,I^t)\subseteq J\omega_R
\quad\Longleftrightarrow\quad
\text{there exists }0\ne c\in R\text{ such that }
cI^{\lceil tq\rceil}\subseteq J^{[q]}
\text{ for all }q\gg 0.
\]
Note that the $F$-rationality hypothesis in the statement of \cite[Theorem~4.5]{HTW} is not needed for the part of its proof used here.

If \(t>r^J(I)\), then \(I^{\lceil tq\rceil}\subseteq (J^{[q]})^*\) for all \(q\gg0\). By \cite[proof of Lemma 7.7]{Meng}, there exists $0 \ne c \in R$ such that \(c(J^{[q]})^*\subseteq J^{[q]}\) for every \(q=p^e\). This gives $cI^{\lceil tq\rceil}\subseteq J^{[q]}$. Hence $r^{J}(I) \ge \inf\{t\geq 0\mid \tau(\omega_{R},I^t)\subseteq J\omega_{R}\}.$

Conversely, suppose \(\tau(\omega_R,I^t)\subseteq J\omega_R\), and choose \(c\) such that $cI^{\lceil tq\rceil}\subseteq J^{[q]}$ for $q\gg 0$. Fix a power \(Q\) of \(p\) and \(z\in I^{\lceil tQ\rceil}\). For every sufficiently large $q$,
\[cz^q\in cI^{q\lceil tQ\rceil}\subseteq cI^{\lceil tQq\rceil}\subseteq J^{[Qq]}=(J^{[Q]})^{[q]}.\]
Thus \(z\in(J^{[Q]})^*\), so $r^J_I(Q)<\lceil tQ \rceil$. Dividing by $Q$ and letting $Q \to \infty$ gives $r^J(I) \le t$. This yields $r^{J}(I) \le \inf\{t\geq 0\mid \tau(\omega_{R},I^t)\subseteq J\omega_{R}\}.$
\end{proof}

For each fixed rational number \(t\geq 0\), the reduction of \(\mathcal J(\omega_R,I^t)\) agrees with \(\tau(\omega_{R_s},I_s^t)\) on a dense open set of fibers depending on \(t\) \cite[Remark 6.12]{lambda-threshold}. At the level of thresholds, \cite[Proposition 4.10]{HTW} therefore gives 
\begin{equation}\label{eq-lambda-r}
    r^{J_s}(I_s)\leq \lambda^J(\omega_R,I),\quad\lim_{p\to\infty}r^{J_s}(I_s)=\lambda^J(\omega_R,I),
\end{equation}
where the limit is taken over sufficiently general reductions.

We therefore obtain the following theorem, which recovers Theorem \ref{thm-bcm-eI-eJ} and Theorem  \ref{thm-bcm-eI-eJ-eq} in mixed characteristic and extends both the multiplicity bound and its equality criterion to equal characteristic.

\begin{theorem}\label{thm-bcm-frob-main}
    Let $(R,\mathfrak m,k)$ be a Noetherian local ring of dimension $d\ge1$. Let $I$ be an $\mathfrak m$-primary ideal and $J$ be a parameter ideal. 
    \begin{enumerate}
        \item If $R$ is a complete local domain of mixed characteristic $(0,p)$, then for every perfectoid big Cohen-Macaulay $R^+$-algebra $B$, $$e_R(J)\le \left(\frac{c^J_B(I)}{d}\right)^d e_R(I). $$
        \item If $R$ has equal characteristic $p>0$, then 
        $$e_R(J)\le \left(\frac{r^J(I)}{d}\right)^d e_R(I). $$
        \item If $R$ is a normal local domain essentially of finite type over a field of characteristic zero, then 
        $$e_R(J)\le \left(\frac{\lambda^J(\omega_R,I)}{d}\right)^d e_R(I). $$
    \end{enumerate}
    Assume further that $R$ is formally equidimensional, that is, $\dim(\widehat R/P)=d$ for every $P\in \Min(\widehat R)$. Then in each (i) -(iii), the equality holds if and only if $\overline{J^a}=\overline{I^b}$ for some integers $a,b \ge 1$. For such $a,b$, we have $c^J_B(I)=\frac{bd}{a}$, or $r^J(I)=\frac{bd}{a}$, $\lambda^J(\omega_R,I)=\frac{bd}{a}$, respectively.
\end{theorem}
\begin{proof}
    Theorem \ref{thm-bcm-eI-eJ} and Theorem \ref{thm-bcm-eI-eJ-eq} give the assertion in mixed characteristic. Now assume that $R$ has equal characteristic $p>0$.

    For $q=p^e$, let \(n_q=\max\{n:I^n\nsubseteq(J^{[q]})^*\}\). Applying Theorem \ref{thm-main}(ii) to \(I^{n_q+1}\subseteq(J^{[q]})^*\), we obtain
    \[q^d e_R(J)=e_R(J^{[q]}) \le \left(\frac{n_q+d}{d}\right)^d e_R(I). \] Letting $q \to \infty$ and passing to the limit gives (ii).

    Suppose $\overline{J^a}=\overline{I^b}$ for some $a,b \ge 1$. The definition gives \(r^J(I^b)=r^J(I)/b\). It also gives \(r^J(U)=r^J(V)\) whenever \(\overline U=\overline V\). Indeed, \(U\) and \(V\) are both reductions of \(H=U+V\). There exists an integer $k_1$ such that $$U^{n+k_1} \subseteq H^{n+k_1} \subseteq V^n$$ for all $n\ge 0$. Then for every $m$ such that $V^m \subseteq (J^{[q]})^*, U^{m+k_1} \subseteq (J^{[q]})^*$. This gives \(r_U^J(q)\le r_V^J(q)+k_1\). Similarly, there exists $k_2$ such that \(r_V^J(q)\le r_U^J(q)+k_2\). Dividing by $q$, we have \(r^J(U)=r^J(V)\).
    
    Moreover, (ii) and \(J^{d(q-1)+1}\subseteq J^{[q]}\) give \(r^J(J)=d\). Thus 
    $$\frac{r^J(I)}{b}=r^J(I^b)=r^J(J^a)=\frac{r^J(J)}{a}=\frac{d}{a}. $$ Since \(b^d e_R(I)=a^d e_R(J)\), equality follows and $r^J(I)=\frac{bd}{a}$.

    Conversely, suppose that \(R\) is formally equidimensional and the equality holds. First assume that \(R\) is a complete normal domain. The case $d=1$ follows easily by taking orders in the discrete valuation ring $R$. If $d \ge 2$, put $r=d-1$. For each $c> r^J(I)$ and $q$ sufficiently large, $I^{\lceil cq \rceil} \subseteq (J^{[q]})^*=J^{[q]}R^+ \cap R$ by \cite[Theorem 5.1]{tight-cl-plus-cl}. Therefore, condition \eqref{condition-frobenius-c} holds for $c$. For each $f$ chosen as in Lemma \ref{lemma-f-exists}, by \eqref{eq-V-longeq-mainthm} and the proof of Proposition \ref{prop-frob-c-e_J}, we get
    \[(\frac rc)^r e_R(J)\le V(1/c;I,f)\le \frac{r^r c}{d^d}e_R(I).\]
    As $c \to r^J(I)$, the two bounds coincide. Hence $V$ attains its upper bound in \eqref{eq-max-V}. By the same argument in the proof of Theorem \ref{thm-bcm-eI-eJ-eq}, $\overline{J^a}=\overline{I^b}$ for some integers $a,b \ge 1$ and $r^J(I)=\frac{bd}{a}$.

    Finally, for each \(P\in\operatorname{Min}(\widehat R)\), let \(S_P\) be the normalization of \(\widehat R/P\). Put $\rho=r^J(I)$, \(\rho_P=r^{JS_P}(IS_P)\). As in the proof of Theorem \ref{thm-main}, tight closure containments persist in \(S_P\), so \(\rho_P\le\rho\). Since $S_P$ is a complete local domain of dimension $d$, we have
    \begin{equation}\label{eq-rho-rhoP}
        d^d e_{S_P}(JS_P)\le \rho_P^d e_{S_P}(IS_P)\le \rho^d e_{S_P}(IS_P).
    \end{equation}
    By the associativity formula and finite-extension formula, the equality for $R$ forces the equality in \eqref{eq-rho-rhoP} for every $P$. Then $\rho_P=\rho$. And the equality in the case of complete local domain gives $\rho=\rho_P=\frac{b_Pd}{a_P}$ and $\overline{J^{a_P}S_P}=\overline{I^{b_P} S_P}$ for every $P \in \Min(\widehat R)$. Then there exist integers $a,b$ such that $\frac{b}{a}=\frac{b_P}{a_P}=\frac{\rho}{d}$ for all $P\in \Min(\widehat R)$, hence $\overline{J^aS_P}=\overline{I^bS_P}$ for all $P\in \Min(\widehat R)$. Since $S_P$ is integral over $\widehat{R}/P$, \cite[Proposition 1.6.1]{Integral-closure-ideal} gives $\overline{J^a(\widehat{R}/P)}=\overline{I^b(\widehat{R}/P)}$, then $\overline{J^a\widehat R}=\overline{I^b\widehat R} $ by \cite[Proposition 1.1.5]{Integral-closure-ideal}, and $\overline{J^a}=\overline{I^b}$ by \cite[Proposition 1.6.2]{Integral-closure-ideal}.

    It remains to prove (iii). Let \((R_s,I_s,J_s)\) be a sufficiently general reduction to positive characteristic as above. As in the proof of Theorem \ref{thm-main}, by spreading out a parameter reduction of \(I\) and composition series of the corresponding Koszul homology modules, we may assume that \(e_{R_s}(I_s)=e_R(I)\) and \(e_{R_s}(J_s)=e_R(J)\). Thus (ii) and \eqref{eq-lambda-r} give
    \begin{equation}\label{eq-e-r-lambda-ineq}
        d(\frac{e_R(J)}{e_R(I)})^{\frac{1}{d}}=d(\frac{e_{R_s}(J_s)}{e_{R_s}(I_s)})^{\frac{1}{d}} \le r^{J_s}(I_s) \le \lambda^J(\omega_R,I).
    \end{equation}

    Suppose the equality holds for (iii). Then the equalities in \eqref{eq-e-r-lambda-ineq} hold. Since $R$ is normal of equicharacteristic zero, the general closed fiber is geometrically normal. In particular, \(R_s\) is normal, and hence formally equidimensional. By (ii), there exist integers $a_s,b_s$ such that $\overline{J_s^{a_s}}=\overline{I_s^{b_s}}$ and $\frac{b_s}{a_s}=\frac{r^{J_s}(I_s)}{d}=\frac{\lambda^{J}(\omega_R,I)}{d}$. Therefore, we can write $\frac{b_s}{a_s}=\frac{b}{a}$ for some integers $a,b$ independent of $s$. It follows that $\overline{J_s^{a}}=\overline{I_s^{b}}$.

    Set \(H=J^a+I^b\). By spreading out a parameter reduction of $H$, we furthermore have $H_s=J_s^a+I_s^b$ and $e_{R_s}(H_s)=e_R(H)$. $\overline{J_s^{a}}=\overline{I_s^{b}}$ then gives
    \[e_R(J^a)=e_{R_s}(J_s^a)=e_{R_s}(H_s)=e_R(H)=e_R(I^b).\] By \cite[Theorem 11.3.1]{Integral-closure-ideal}, since $J^a\subseteq H,\ I^b \subseteq H$, we have $\overline{J^a}=\overline{H}=\overline{I^b}$.

    Conversely, suppose that \(\overline{J^a}=\overline{I^b}\) for some \(a,b\ge1\). Then \(e_R(J^a)=e_R(H)=e_R(I^b)\), where $H=J^a+I^b$ is as above. These three multiplicities are preserved on every sufficiently general fiber, so the same application of \cite[Theorem 11.3.1]{Integral-closure-ideal} gives \(\overline{J_s^a}=\overline{H_s}=\overline{I_s^b}\). By (ii), $r^{J_s}(I_s)=\frac{bd}{a}$. Passing to the limit by \eqref{eq-lambda-r} gives $\lambda^J(\omega_R,I)=\frac{bd}{a}$. Since \(a^d e_R(J)=b^d e_R(I)\) by \(\overline{J^a}=\overline{I^b}\), the equality of (iii) follows.
\end{proof}
In particular, if $R$ has equicharacteristic $p>0$, the $F$-threshold $c^J(I)$ is defined as
\[\nu^J_I(q)=\max\{n\ge 0\mid I^n\nsubseteq J^{[q]}\},\quad c^J(I)=\lim_{q=p^e\to\infty}\frac{\nu^J_I(q)}{q}.\]
Since $J^{[q]} \subseteq (J^{[q]})^*$, we have $r^J(I) \le c^J(I)$. Therefore, Conjecture \ref{conj-HMTW} follows directly.

Assume further that $R$ is formally equidimensional. Then equality in Conjecture \ref{conj-HMTW} holds if and only if $\overline{J^a}=\overline{I^b}$ for some integers $a,b\geq 1$. Indeed, equality forces $r^J(I)=c^J(I)$, so the necessity follows from Theorem~\ref{thm-bcm-frob-main}(ii). Conversely, if
$\overline{J^a}=\overline{I^b}$, then by \cite[Proposition~2.2(2),(3) and Example~2.7(i)]{HMTW},
\[\frac{c^J(I)}{b}=c^J(I^b)=c^J(J^a)=\frac{c^J(J)}{a}=\frac{d}{a}.\]
Since $a^d e_R(J)=b^d e_R(I)$, equality follows.

For the equality criterion in general, we have
\begin{theorem}\label{thm-main-eq}
    In the setting of Theorem \ref{thm-main}, assume further that $R$ is formally equidimensional. The equalities in Theorem \ref{thm-main} hold in both inequalities if and only if $\overline{J^d}=\overline{I^{M+d-1}}.$
\end{theorem}
\begin{proof}
    One direction holds easily. If $\overline{J^d}=\overline{I^{M+d-1}}$, then $$d^de(J)=e(J^d)=e(I^{M+d-1})=(M+d-1)^d e(I).$$

    Conversely, suppose that \(d^d e_R(J)=(M+d-1)^d e_R(I)\). As in the proof of Theorem \ref{thm-main}, pass to the complete local domains \(S=\widehat R/P\), where \(P\in\operatorname{Min}(\widehat R)\). By formal equidimensionality, each such \(S\) has dimension \(d\). Theorem \ref{thm-main} gives \(d^d e_S(JS)\le (M+d-1)^d e_S(IS)\) on each component, so the associativity formula forces equality on every component. Since equality of integral closures can be checked after completion and modulo the minimal primes, we may assume that \(R\) is a complete local domain.

    In mixed characteristic, the proof of Theorem \ref{thm-mix-main} gives a perfectoid big Cohen–Macaulay \(R^+\)-algebra \(B\) for which \(c_B^J(I+J)\le M+d-1\). Then \(c^J_B(I) \le c_B^J(I+J)\le M+d-1\). The equality and Theorem \ref{thm-bcm-eI-eJ} together give $$M+d-1=d(\frac{e_R(J)}{e_R(I)})^{\frac{1}{d}} \le c^J_B(I)\le M+d-1.$$ Therefore, $c^J_B(I)=M+d-1$. Theorem \ref{thm-bcm-eI-eJ-eq} then gives $\overline{J^d}=\overline{I^{M+d-1}}$. For the remaining cases, by the proof of Theorem \ref{thm-main}, it reduces to the case $I^M \subseteq J$. After a module-finite extension of complete local domains if necessary, we may choose a reduction $Q$ of $I$ that is a parameter ideal.

    Suppose first that $\chara R=p>0 $. For every $q=p^e$, by \eqref{eq-Q^q-monomial}, we have
    $$Q^{(M+d-1)q} \subseteq (Q^M)^{[q]} \subseteq J^{[q]}.$$ Since $\overline{Q}=\overline{I}$, we have $r^J(I)=r^J(Q) \le M+d-1$. The equality and Theorem \ref{thm-bcm-frob-main}(ii) give $$M+d-1=d(\frac{e_R(J)}{e_R(I)})^{\frac{1}{d}} \le r^J(I)\le M+d-1.$$ By the equality criterion in Theorem \ref{thm-bcm-frob-main}(ii), we get $\overline{J^d}=\overline{Q^{M+d-1}}=\overline{I^{M+d-1}}$.

    Finally, suppose that \(R\) has equal characteristic zero. We use the same argument as Theorem \ref{thm-bcm-frob-main}. Set \(H=Q^{M+d-1}+J^d\) with a reduction $U$ of $H$ that is a parameter ideal. Apply the Artin approximation and reduction modulo $p$ method in the proof of Theorem \ref{thm-main} to the generators of $Q,J,U$, the relations
    $$Q^M \subseteq J, \quad U \subseteq H, \quad H^{t+1}=UH^t $$ for a fixed number $t$ and the Euler characteristics of $Q,J,U$. Passing to the completion if necessary, we obtain a $d$-dimensional complete local ring $S$ of positive characteristic with parameter ideals $Q',J',U'$ such that $U'$ is a reduction of $H'=(Q')^{M+d-1}+(J')^d$ and \[e_S(Q')=e_R(Q),\quad e_S(J')=e_R(J),\quad e_S(H')=e_S(U')=e_R(U)=e_R(H).\] Moreover, the equality gives \(e_S((Q')^{M+d-1})=e_S((J')^d)\). Note that we do not force $S$ to be equidimensional. By Theorem \ref{thm-main} and the associativity formula, this equality holds on every component \(D=S/P\), where $P \in \Min (S)$ and $\dim S/P=d$. The positive characteristic case applied to $D$ gives \[\overline{(Q'D)^{M+d-1}}=\overline{(J'D)^d}=\overline{H'D}.\] By the associativity formula, summing over these minimal primes gives \(e_S(H')=e_S((Q')^{M+d-1})=e_S((J')^d)\). Consequently, \[e_R(H)=e_R(Q^{M+d-1})=e_R(J^d).\] By \cite[Theorem 11.3.1]{Integral-closure-ideal}, since $Q^{M+d-1} \subseteq H,\ J^d \subseteq H$, we have $\overline{I^{M+d-1}}=\overline{Q^{M+d-1}}=\overline{H}=\overline{J^d}$.
\end{proof}

\section{Applications to singularities}\label{section-application}

\subsection{Multiplicities and perfectoid pure thresholds}\label{section-5.1}
Let $(R,\mathfrak m,k)$ be a Noetherian local ring of residue characteristic $p>0$ and $T$ a perfectoid $R$-algebra. For ideals $\mathfrak a,K$ of $T$ with $\mathfrak a\subseteq\sqrt K$, the rational
powers threshold of Cai, Fayolle, Ma, Schwede, Smirnov, Tucker and Waldron \cite[Definition 7.1, Definition 7.2]{ppt} is
$$\operatorname{Pt}(\mathfrak a,K)=\sup\{s\in\mathbb Q_{\ge0}:\overline{\mathfrak a^s}\not\subseteq K\}, $$ where $$\overline{\mathfrak a^{u/v}}=\{x\in T:x^v\in\overline{\mathfrak a^u}\}$$ for a positive rational number $\frac{u}{v}$. We put \(\overline{\mathfrak a^0}=T\). 

For an $R$-linear map $\psi:N\to N'$ and $b\in T$, set
$\iota_b:R\to T$, $r\mapsto rb$. Then \cite{pps} gives
\[
 \begin{aligned}
 \psi\text{ pure}
 &\ \Longleftrightarrow\
 \ker(1_M\otimes_R\psi)=0\quad\text{for every $R$-module }M,\\
 R\text{ perfectoid pure}
 &\ \Longleftrightarrow\
 \exists\,T\text{ perfectoid over }R\text{ with }\iota_1\text{ pure}.
 \end{aligned}
\]
Put $\mathcal I^R(T)=\{b\in T:\iota_b\text{ is not pure}\}$. We will use $\mathcal{I}(T)$ if $R$ is clear. Then $\mathfrak mT \subseteq \mathcal{I}(T)$, since $k\otimes_R\iota_b=0$ for $b\in\mathfrak mT$, see \cite[Definition 2.23, Lemma 2.24]{ppt}. Fix $\mathfrak{a} \subset R$ a proper ideal. For a perfectoid $R$-algebra $T$ such that $\mathfrak{a}T=(x_1,\dots,x_g)$, with each $x_i$ admitting compatible $p$-power roots in $T$, put \cite[Definition 7.9]{ppt}
$$\ppt(\mathfrak{a};T)=\operatorname{Pt}(\mathfrak{a}T,\mathcal I^R(T)),
 \quad \ppt(\mathfrak{a})=\sup_T\operatorname{ppt}(\mathfrak{a};T), $$ where $T$ ranges over all such perfectoid $R$-algebras.

\begin{proposition}\label{prop-ppt-bcm}
Let $R$ be a complete local domain of mixed characteristic $(0,p)$ and $B$ a perfectoid big Cohen-Macaulay $R^+$-algebra. For $0\ne I,J\subseteq \mathfrak m$ with $I\subseteq\sqrt J$,\[c_B^J(I)=\operatorname{Pt}(IB,JB).\]
If $R$ is regular, then
\[\ppt(I;B)=c_B^{\mathfrak m}(I),\quad\ppt(I)=c_{\widehat{R^+}_{p}}^{\mathfrak m}(I),\] where $\widehat{R^+}_p$ is the $p$-adic completion of $R^+$.
\end{proposition}
\begin{proof}
    We identify \(R^+\) with its image in \(B\) under the map $R^+\rightarrow B$. By persistence of integral dependence, \(\overline{(IR^+)^s}\subseteq \overline{(IB)^s}\) for every rational number $s \ge 0$. Hence the definition \eqref{eq-def-LR+>t} gives
    $$c_B^J(I)
 =\sup\{s\in\mathbb Q_{\ge0}:\overline{(IR^+)^s} \nsubseteq JB\}\le\operatorname{Pt}(IB,JB).$$

    Fix $I=(f_1,\ldots,f_h)$ and $p$-power roots in $R^+$ with $f_i^{1/p^0}=f_i$ and $(f_i^{1/p^{e+1}})^p=f_i^{1/p^e}$. For $q=p^e$, $e\ge0$, and $\alpha=(\alpha_1,\dots,\alpha_h)\in\mathbb Z_{\ge0}^h$, put $|\alpha|=\sum_i\alpha_i$ and $f^{\frac{\alpha}{q}}=\prod_i(f_i^{\frac{1}{q}})^{\alpha_i}$. By \cite[Theorem 7.5]{ppt},
    \begin{equation}\label{eq-Pt-I-J}
        \operatorname{Pt}(IB,JB)
 =\sup_{\substack{q,\alpha\\f^{\alpha/q} \notin JB}}\frac{|\alpha|}{q}.
    \end{equation}
    If $f^{\frac{\alpha}{q}} \notin JB$ and $0\le t<\frac{|\alpha|}{q}$, then
    $$(f^{\frac{\alpha}{q}})^q\in I^{|\alpha|}R^+
 \ \Rightarrow\ f^{\frac{\alpha}{q}}\in(IR^+)_{>t}
 \ \Rightarrow\ (IR^+)_{>t}\not\subseteq JB.$$
 Hence $c_B^J(I)\ge \frac{|\alpha|}{q}$, also for $|\alpha|=0$ since
$JB\subseteq\mathfrak mB\ne B$. Taking the supremum in \eqref{eq-Pt-I-J} gives $c_B^J(I)=\operatorname{Pt}(IB,JB).$

If $R$ is regular, $B$ is flat by \cite[proof of Theorem 9.1]{Huneke-tight-closure}
and faithfully flat since $\mathfrak mB\ne B$. \cite[Lemma 2.27(f)]{ppt} then gives $\mathcal{I}^R(B)=\mathcal{I}^R(R)B=\m B$. The $R^+$-algebra $\widehat{R^+}_p$ is perfectoid big Cohen-Macaulay, so \cite[Proposition 7.25]{ppt} gives 
$$\ppt(I)=\ppt(I;\widehat{R^+}_{p})=c_{\widehat{R^+}_{p}}^{\mathfrak m}(I).$$
\end{proof}

\begin{corollary}\label{cor-e-ppt}
    Let $(R,\mathfrak m)$ be a regular local ring of mixed characteristic $(0,p)$ and dimension $d\ge1$. For every $\mathfrak m$-primary ideal $I$, 
    $$e(I)\ppt(I)^d \ge d^d.$$
    The equality holds if and only if $\overline{I}=\m^n$ for some integer $n>0$. In this case, $\ppt(I)=\frac{d}{n}$.
\end{corollary}
\begin{proof}
    We have $e_{\widehat R}(I \widehat{R})=e_R(I)$ and by \cite[Corollary 7.16]{ppt} $\ppt_{\widehat R}(I\widehat{R})=\ppt_R(I)$. The result then follows directly from Theorem \ref{thm-bcm-frob-main} and Proposition \ref{prop-ppt-bcm}. For the equality criterion, apply Theorem \ref{thm-bcm-frob-main} on $\widehat{R}$, the $\m$-adic completion of $R$. Then $\overline{I^b\widehat R}=(\mathfrak m\widehat R)^a$ for some integers $a,b \ge 1$. Since $R \to \widehat R$ is faithfully flat, $\overline {I^b}=\mathfrak m^a$. Since $R$ is regular, the $\mathfrak m$-adic order is a valuation. Hence $a=b\operatorname{ord}_{\mathfrak m}(I)=bn$ for some integer $n\geq 1$. The valuative criterion then gives $\overline I=\mathfrak m^n$. The converse is immediate.
\end{proof}

\subsection{Multiplicity bounds for local complete intersections}\label{section-5.2}
Huneke, Musta\c{t}\u{a}, Takagi and Watanabe observed that their conjecture, Conjecture \ref{conj-HMTW}, and its characteristic-zero analogue would imply $e(R)\le 2^{\dim R-1}$ for $F$-rational or rational complete intersections \cite[Proposition 5.4]{HMTW}. Building on this observation, we establish a mixed-characteristic analogue of this multiplicity bound. For log canonical complete intersections, Shibata conjectured that $e(R)\le 2^{\dim R-\lceil\lct_R(\m)\rceil}$ in \cite[Conjecture 1.3]{Shi-quotient} with equality if and only if $\operatorname{edim}R=2\dim R-\lceil\lct_R(\m)\rceil$. He proved the assertion for canonical complete intersections of dimension at most $32$ and for abelian quotient complete intersections \cite[Theorem~5.6]{Shi-mult},
\cite[Theorems~1.4--1.5]{Shi-quotient}. Our Theorem~\ref{thm-Shibata} proves the conjecture and gives analogues in positive and mixed characteristic.

Recall that a Noetherian local ring $(R,\m)$ is a complete intersection if its completion is the quotient of a regular local ring by a regular sequence.

Combining Theorem \ref{thm-main}, the proof of \cite[Proposition~5.4]{HMTW}  gives the following lemma.
\begin{lemma}\label{lemma-artin-ci}
    Let $(A,\mathfrak n,k)$ be an Artinian local complete intersection with
$\mathfrak n\ne0$. Set $h=\operatorname{edim} A=\dim_k(\mathfrak n/\mathfrak n^2)$, $s=\max\{i\ge0:\mathfrak n^i\ne0\}$. Then $h \le s$, and $$2^h \le \ell_A(A)\le(1+\frac{s}{h})^h\le 2^s.$$
\end{lemma}
\begin{proof}
Following the proof of \cite[Proposition 5.4]{HMTW}, write $A=S/J$, where $(S,\mathfrak q)$ is a regular local ring of dimension $h$ and $J\subseteq\mathfrak q^2$ is a parameter ideal. Since
$\mathfrak q^{s+1}\subseteq J\subseteq\mathfrak q^2$, we have
\[2^h=e_S(\mathfrak q^2) \le e_S(J)=\ell_A(A) \le (1+\frac{s}{h})^h,\]
where the last inequality follows from Theorem~\ref{thm-main}(i). In particular, $h\le s$. Hence
\[(1+\frac{s}{h})^h\le 2^s\]
by the weighted arithmetic-geometric mean inequality applied to $h$ copies of $1+\frac{s}{h}$ and $s-h$ copies of $1$.
\end{proof}

For the definitions below we use \cite[Section 3]{ma-skoda}. Let $R$ be a Noetherian reduced ring. We call $R$ a \emph{birational derived splinter} if the natural map
\[
    R \longrightarrow \mathbb{R}\Gamma(Y,\mathcal{O}_Y)
\]
admits a left inverse for every proper birational morphism $\pi\colon Y\to\operatorname{Spec} R$.

Given an ideal $J\subseteq R$, let $Y\to\operatorname{Spec} R$ be the blowup along $J$. Consider the reduced blowup square
\[
\begin{tikzcd}
    F \arrow[r] \arrow[d] & Y \arrow[d] \\
    V(\sqrt{J}) \arrow[r] & \operatorname{Spec} R
\end{tikzcd}
\]
with $F$ the reduced preimage of $V(\sqrt{J})$. The reduced blowup square defines $D_J^\bullet$ by the distinguished triangle
\[
    D_J^\bullet
    \longrightarrow
    \mathbb{R}\Gamma(Y,\mathcal{O}_Y)\oplus R/\sqrt{J}
    \longrightarrow
    \mathbb{R}\Gamma(F,\mathcal{O}_F)
    \xrightarrow{+1} {}
\]
We call $R$ a \emph{reduced blowup-square splinter} if the induced map $R\to D_J^\bullet$ admits a left inverse for every ideal $J\subseteq R$.

\begin{theorem}\label{thm-ci-sing}
    Let $(R,\mathfrak m,k)$ be a reduced Noetherian local complete intersection and put $d=\dim R\ge1$, $h=\dim_k(\mathfrak m/\mathfrak m^2)-d$. If $h>0$, the following bounds hold.
\begin{enumerate}
\item If $R$ is a birational derived splinter, then
\[
 h\le d-1,\qquad e(R)\le (1+\frac{d-1}{h})^h\le2^{d-1}.
\]
This applies to pseudo-rational singularities, in particular to rational singularities essentially of finite type over a field of characteristic zero and to $F$-rational, BCM-rational or $+$-rational local complete intersections.
\item If $R$ is a reduced blowup-square splinter, then
\[
 h\le d,\qquad e(R)\le (1+\frac{d}{h})^h\le2^d .
\]
This applies to Du Bois singularities essentially of finite type over a field of characteristic zero. For $\chara k=p>0$, it applies to perfectoid pure local complete intersections, in particular to $F$-pure local complete intersections when $\operatorname{char}R=p$.
\end{enumerate}
\end{theorem}
\begin{proof}
    By \cite[Remark 3.8]{ma-skoda}, we can assume that $R$ has an infinite residue field by passing to its strict Henselization. 

    Let $Q=(y_1,\ldots,y_d)$ be a minimal reduction of $\mathfrak m$, and set $A=R/Q$, $\n=\m/Q$. The images of $y_1,\ldots,y_d$ in $\mathfrak m/\mathfrak m^2$ are linearly independent, so $\operatorname{edim} A=\dim_k (\n / \n^2)=\dim_k \m/(\m^2+Q)=\dim_k(\m/\m^2)-d=h.$ Since $R$ is a local complete intersection and $Q$ is a parameter ideal, $A$ is an Artinian complete intersection with $\ell_A(A)=e_R(Q)=e(R)$.
    By \cite[Theorems 3.12, Theorem 3.18]{ma-skoda},
\[
 \begin{aligned}
 R\text{ birational derived splinter}
   &\quad\Longrightarrow\quad \mathfrak m^d\subseteq\overline{Q^d}\subseteq Q,\\
 R\text{ reduced blowup-square splinter}
   &\quad\Longrightarrow\quad \mathfrak m^{d+1}\subseteq\overline{Q^{d+1}}\subseteq Q .
 \end{aligned}
\]
This gives $\max\{i:(\mathfrak mA)^i\ne0\}\le d-1$ and $\max\{i:(\mathfrak mA)^i\ne0\}\le d$ for birational derived splinter and reduced blowup-square splinter, respectively. The results then follow by Lemma \ref{lemma-artin-ci}. 

The stated singularity classes satisfy the required conditions by \cite[Remark 3.10, Theorem 3.12 and Proposition 3.16]{ma-skoda}. Specifically, the definition of BCM-rationality in \cite[Definition 3.1]{BCM-rational} requires \(R\) to be excellent, so \cite[Remark 3.10]{ma-skoda} applies. If \(R\) is \(F\)-rational, then it is weakly \(F\)-regular by \cite[Corollary 4.7(a)]{F-regular}, since \(R\) is Gorenstein. Thus \(R\) is a splinter by \cite[Remark 2.4.1(2)]{splinter}, and hence a birational derived splinter by \cite[Theorem 1.4]{bhatt-splinter}. If \(R\) is \(+\)-rational, then \(H^d_{\mathfrak m}(R)\to H^d_{\mathfrak m}(S)\) is injective for every module-finite extension of domains \(R\subseteq S\). Since \(R\) is Gorenstein, local duality implies that \(\operatorname{Hom}_R(S,R)\to R\), \(\varphi\mapsto\varphi(1)\) is surjective. Thus every such extension splits, so \(R\) is a splinter. Since the residue field of \(R\) has positive characteristic by the definition of \(+\)-rational in \cite[Remark 3.10]{ma-skoda}, \(R\) is a derived splinter by \cite[Theorem 8.4.10]{Bhatt-pHT}. In particular, $R$ is a birational derived splinter. The rings listed in (ii) are reduced blowup-square splinters by \cite[Proposition 3.16]{ma-skoda}, since perfectoid purity implies lim-perfectoid purity by \cite[Corollary 4.26]{pps}.
\end{proof}

\begin{theorem}\label{thm-Shibata}
Let $(R,\m,k)$ be a Noetherian local complete intersection of dimension
$d\ge1$. Put $h=\operatorname{edim}R-d$.
Suppose that one of the following holds.
\begin{enumerate}
\item $R$ is essentially of finite type over a field of characteristic zero and has log canonical singularities. Set $c=\lct(\m)$.
\item $R$ is $F$-finite of characteristic $p>0$ and has $F$-pure singularities. Set $c=\fpt(\m)$.
\item $R$ is of mixed characteristic $(0,p)$ and has perfectoid pure singularities. Set $c=\ppt(\m)$.
\end{enumerate}
Then $0\le h\le d-\lceil c\rceil$ and if $h>0$,
$$e(R)\le (1+\frac{d-\lceil c\rceil}{h})^h \le 2^{d-\lceil c\rceil}.$$
Moreover, the following are equivalent:
\begin{enumerate}[label=(\alph*)]
    \item $e(R)=2^{d-\lceil c\rceil}.$
    \item $h=d-\lceil c\rceil$.
    \item $\operatorname{edim}R=2d-\lceil c\rceil.$
\end{enumerate}
\end{theorem}

\begin{proof}
    In \textup{(ii)}, $F$-purity is equivalent to perfectoid purity \cite[Remark~4.3]{pps}, and $c=\ppt(\m)$ by \cite[Definition~7.9 and Proposition~7.22]{ppt}. Thus, to prove \textup{(ii)} and \textup{(iii)}, it suffices to assume that $R$ is perfectoid pure of residue characteristic $p>0$ and $c=\ppt(\m)$.

    If $h=0$, then $R$ is regular, so $e(R)=1$ and $c=d$ by \cite[Example~11.1.11]{Integral-closure-ideal}, \cite[Example~1.5]{Mustata-lct} and \cite[Corollary~7.21]{ppt}. Assume $h>0$.
    
    As in the proof of Theorem~\ref{thm-ci-sing}, we may assume that $k$ is infinite by passing to the
    strict Henselization if necessary. In case \textup{(ii)} or \textup{(iii)}, this also preserves perfectoid purity and $c$ by \cite[Theorem~7.28]{ppt}.

    Following the proof of Theorem~\ref{thm-ci-sing}, for any minimal reduction $Q$ of $\m$, the ring $A=R/Q$ is then an Artinian complete intersection with $\operatorname{edim}A=h$ and $\ell_A(A)=e(R)$. It suffices to show $c \le d$ and find one such $Q$ with $\m^{d+1-\lceil c\rceil} \subseteq Q$. Indeed, setting $s=\max\{i\ge0:(\m A)^i\ne0\}$, Lemma~\ref{lemma-artin-ci} gives $h \le s \le d-\lceil c\rceil$ and
    $$2^h\le e(R)=\ell_A(A)\le(1+\frac{s}{h})^h\le(1+\frac{d-\lceil c\rceil}{h})^h \le 2^{d-\lceil c\rceil}.$$
    The last inequality follows from the arithmetic--geometric mean inequality applied to $h$ copies of $1+(d-\lceil c\rceil)/h$ and $d-\lceil c\rceil-h$ copies of $1$, and is strict if $h<d-\lceil c\rceil$. If $h=d-\lceil c\rceil$, equality holds throughout. Thus \textup{(a)} and \textup{(b)} are equivalent, while the equivalence of \textup{(b)} and \textup{(c)} follows from the definition of $h$.

    In \textup{(ii)} and \textup{(iii)}, $0\le c\le d$ by \cite[Remark~7.11(b) and Corollary~7.30]{ppt}. For $c=0$ the proof of Theorem \ref{thm-ci-sing}\textup{(ii)} gives $\m^{d+1}\subseteq Q$. If $c>0$, $\m^{d+1-\lceil c\rceil} \subseteq Q$ follows from \cite[Proposition~7.31]{ppt}. In \textup{(i)}, $R$ is Gorenstein since it is a complete intersection, and has Du Bois singularities by \cite[Theorem~1.4]{KK10}. Hence, the proof of \cite[Lemma~5.7(2),(3)]{STV17} applies to $\Spec R$ and yields
    $$c=\lct_R(\m)\le d \quad \text{and} \quad \m^{d+1-\lceil c\rceil}\subseteq Q.$$ This finishes the proof.
\end{proof}

\begin{example}\label{example-lc}
Both multiplicity bounds in Theorem~5.5 are sharp for every $h\geq 1$.

Let $h\geq 1$ and $u\geq 2$ be integers, and let
$X\subseteq\mathbb{A}_{\mathbb{C}}^{(u+1)h}$ be the affine cone over
a smooth complete intersection
$Y\subseteq\mathbb{P}_{\mathbb{C}}^{(u+1)h-1}$ defined by $h$ general
homogeneous polynomials of degree $u$. Set $(R,\mathfrak m)=\mathcal O_{X,0}$.
Since $X$ is a complete intersection of dimension at least two and is
smooth away from the origin, it is normal by Serre's criterion. We have
\[
d=\dim R=uh,\qquad
\operatorname{edim}R=(u+1)h,\qquad
e(R)=u^h,
\]
where the last equality follows from the Hilbert series
\[
\operatorname{Hilb}_{\operatorname{gr}_{\mathfrak m}R}(t)
=\frac{(1-t^u)^h}{(1-t)^{(u+1)h}}
=\frac{(1+t+\cdots+t^{u-1})^h}{(1-t)^{uh}}.
\]

Let $\pi\colon\widetilde X\to X$ be the blowup at the origin with
exceptional divisor $E$. Since $\widetilde X$ is the total space of
$\mathcal O_Y(-1)$ and $E\simeq Y$ is the zero section, $\pi$ is a
log resolution of $(X,\mathfrak m)$. By adjunction on the blowup of
$\mathbb A_{\mathbb C}^{(u+1)h}$ at the origin, we have
\[
K_{\widetilde X/X}
=\bigl((u+1)h-1-uh\bigr)E=(h-1)E,
\qquad
\mathfrak m\mathcal O_{\widetilde X}
=\mathcal O_{\widetilde X}(-E).
\]
Thus $R$ has canonical singularities and
\[
c=\operatorname{lct}(\mathfrak m)
=1+\operatorname{ord}_E(K_{\widetilde X/X})=h.
\]
Consequently,
\[
e(R)=u^h
=\left(1+\frac{d-\lceil c\rceil}{h}\right)^h
\leq 2^{d-\lceil c\rceil}=2^{(u-1)h}.
\]
The first bound is attained for every $u\geq 2$, while the second
is attained if and only if $u=2$.
\end{example}

\newcommand{\etalchar}[1]{$^{#1}$}

\end{document}